\documentclass[11pt, reqno]{amsart}

\usepackage[T1]{fontenc}
\usepackage{amsfonts,amssymb,amsmath,amsthm,amscd,mathtools}
\numberwithin{equation}{section}

\usepackage{rsfso}
\usepackage{palatino}

\usepackage[shortlabels]{enumitem}

\usepackage{fullpage}
\usepackage[unicode=true,colorlinks=true,linkcolor=blue,citecolor=blue]{hyperref}

\makeatletter
\def\namedlabel#1#2{\begingroup
    #2%
    \def\@currentlabel{#2}%
    \phantomsection\label{#1}\endgroup
}

\newtheorem{thm}{Theorem}[section]

\newtheorem{lem}[thm]{Lemma}
\newtheorem{defn}[thm]{Definition}
\newtheorem{prop}[thm]{Proposition}
\newtheorem{cor}[thm]{Corollary}

\newtheorem{rmk}[thm]{Remark}
\newcommand{\be}{\begin{eqnarray}}
\newcommand{\ee}{\end{eqnarray}}
\newcommand{\ben}{\begin{eqnarray*}}
\newcommand{\een}{\end{eqnarray*}}
\newcommand{\beal}{\begin{aligned}}
\newcommand{\enal}{\end{aligned}}
\newcommand{\beq}{\begin{equation}}
\newcommand{\eeq}{\end{equation}}

\newcommand{\gm}{\gamma}

\newcommand{\lb}{\lambda}

\newcommand{\T}{\mathbb{T}}
\newcommand{\R}{\mathbb{R}}

\newcommand{\N}{\mathbb{N}}

\newcommand{\Z}{\mathbb{Z}}

\newcommand{\om}{\omega}

\newcommand{\cD}{\mathcal{D}}

\newcommand{\cC}{\mathcal{C}}

\newcommand{\cF}{\mathcal{F}}

\newcommand{\wt}{\widetilde }

\newcommand{\ol}[1]{\overline{#1}}

\title{Correctors for One-Dimensional Stationary Hamilton--Jacobi Equations in Quasi-Periodic Environments}
\author{Gengyu Liu}
\address{State Key Laboratory of Mathematical Sciences, Academy of Mathematics and Systems Science, Chinese Academy of Sciences, Beijing 100190, China}
\email{liugengyu@amss.ac.cn}
\author{Son N. T. Tu}
\address{Department of Mathematics, Baylor University, Waco, Texas 76706, USA}
\email{son\_tu@baylor.edu}
\author{Jianlu Zhang}
\address{State Key Laboratory of Mathematical Sciences, Academy of Mathematics and Systems Science, Chinese Academy of Sciences, Beijing 100190, China}
\email{jellychung1987@gmail.com}
\begin{document}
\begin{abstract}
We study correctors for one-dimensional stationary Hamilton--Jacobi equations of mechanical type in quasi-periodic media. Our analysis established three things:  a comparison principle, a selection principle,
 and an ergodic rigidity on effective Hamiltonians. The results systemtically reveal the relations between the multiplicity of viscosity solutions and the structure of effective Hamiltonians.
\end{abstract}
\maketitle

\section{Introduction}\label{s1}

We call a continuous function $f:\R\to\R$ \emph{quasi-periodic} if there exist $F\in C(\T^m,\R)$ and a frequency vector $\nu\in\R^m$ such that $f(x)=F(\nu x)$. Throughout the paper, $\nu$ is assumed to be \emph{non-resonant}: $\langle k,\nu\rangle\neq0$ for every $k\in\Z^m\setminus\{0\}$. Quasi-periodic functions form a distinguished subclass of the uniformly almost periodic functions introduced in \cite{bohr_almost_periodic_1947} (see Definition~\ref{defn:uap}). In this paper, we consider a specific type of quasi-periodic Hamilton-Jacobi equations of the form
\begin{equation}\label{eq:hj-intro}
	g(x)u+H(x,u'(x)+P)=c,\quad x\in\R,\  P\in\R,c\in \R, \quad\text{where}\quad 
	H(x,p) := \frac{1}{2}|p|^2 + f(x),
\end{equation}
where $g$ and $f$ are both quasi-periodic. Such a prototype was originally proposed by Lions and Souganidis in \cite{lions_correctors_2003}, to illustrate the main difficulty of obtaining the exact correctors (in occasions with a lack of compactness). Nonetheless, the  paper \cite{lions_correctors_2003} innovatively proposed several aspects towards this difficulty, e.g., the relation between quantitative homogenization and the existence of bounded uniformly continuous (BUC) correctors, the  extending of  the terminology of the Mather theory to noncompact settings, etc. We note that, if $g(x)>0$, then solution of \eqref{eq:hj-intro} exists for all $c\in \R$ (see \cite{crandall_users_1992}). When $g\equiv 0$, \eqref{eq:hj-intro} is the cell problem of an associated homogenization problem, and there exists a unique constant $c = \overline{H}(P)$ for which \eqref{eq:hj-intro} admits either an exact (see \cite{Lions1986HomogenizationEquations}) or an approximate solution (see \cite{Ishii_almost_periodic_1999}).
Inspired by these clues, we aim to give a more clearer description of  $\ol H(P)$, and partially answer their problems in a specific case: one-dimensional quasi-periodic environment. We will reveal a new link between the ergodic properties of \eqref{eq:hj-intro} and the multiplicity of solutions associated, which have not been discovered in existing literature. \medskip

We address three aspects of the problem:
\begin{itemize}
\item[(i)] A \emph{comparison principle} for viscosity solutions of~\eqref{eq:hj-intro}, formulated in terms of the ordering of their associated Mather measures. This new comparison principle generalized the result given by Ishii in \cite{ishii_perrons_1987} to a noncompact, weakly $u-$monotonic case (Section~\ref{s2});
\item[(ii)] A \emph{quantitative vanishing-discount limit} for the  Hamilton-Jacobi equation~\eqref{eq:hj-intro} (by taking $g(x)\equiv\lb$ and letting $\lb\rightarrow 0_+$), including an algebraic convergence rate for $\lambda u_\lambda$. Such an asymptotic scheme is shown to be equivalent to the quantitative homogenization in the unpublished draft \cite{Lions1986HomogenizationEquations} (Section~\ref{s3});
\item[(iii)] An \emph{inverse problem} for the effective Hamiltonian: how much of the distribution of the almost periodic potential $f(x)$ can be recovered from $\overline H(P)$ (with $g\equiv0$). Such an ergodic rigidity phenomenon was ever discovered and explored in \cite{luo_inverse_2016,tran_rigidity_2018} for periodic Hamiltonians. Our result is the first attempt towards  quasi-periodic Hamiltonians  (Section~\ref{s4}).
\end{itemize}

 Since~\eqref{eq:hj-intro} need not admit classical solutions, we work throughout with viscosity solutions. Although some of our conlusions essentially benefit from the one-dimensional setting, we do believe these results is helpful in understanding the higher-dimensional quasi-periodic equations.

We refer to \cite{fathi_theoreme_1997,mather_action_1991,fathi_existence_2004,fathi_pde_2005}
for knowledge on weak KAM theory and Aubry-Mather theory  of periodic Hamilton--Jacobi equations. In the almost periodic setting, no systematical study can be resort to, yet a quantitative homogenization or vanishing discount consideration can be still found in \cite{Ishii_almost_periodic_1999,davini_convergence_2016}.
 As a final remark, we mention that the work \cite{gomes_mather_2012} gave a preliminary framework on defining the  Mather measures for Hamiltonians with an additional group action (That covers the quasi-periodic setting as a specific case), see also \cite{sorrentino_homogenization_2019} for relevant homogenization results. In our recent prteprint \cite{tu_convergence_2026}, convergence rate of quasi-periodic Birkhoff averages was considered, including applications on quantitative homoganization and  statistical regularity of invariant measures w.r.t. perturbations.


\subsection{Main results}

\begin{thm}\label{thm:1}
For \eqref{eq:hj-intro}, we take $P=0$, $f(x)=F(\om x)$, $g(x)=G(\nu x)$ with nonconstant $F\in C(\T^m,\R)$,  $G\in C(\T^n,\R)$, $\min_{\T^n}G=0$ and both $\om\in\R^m$, $\nu\in\R^n$ are non-resonant ($n, m\in \Z_+$). Moreover, we also assume the augmented vector $\wt\nu:=(\om,\nu)\in\R^{m+n}$ is non-resonant.
\begin{itemize}
\item[(i)]  For any \(c\in [\max_{\mathbb{T}^m}F,+\infty)\) input to the right hand side of \eqref{eq:hj-intro}, we can find a viscosity solution $u_c\in\mathrm{BUC}(\R)$.
\item[(ii)] There exists a set $E_c^-:=\{x\in\R:F(\om x)=c,\ G(\nu x)=0\}$, such that for any two solutions $u,v\in\mathrm{BUC}(\R)$ of \eqref{eq:hj-intro} satisfying $u(x)\le v(x)$ on $E_c^-$, we have $u\le v$ on $\R$. In particular, for every $c>\max_{\T^m}F$, equation~\eqref{eq:hj-intro}
has at most one {\rm BUC} viscosity solution. The same uniqueness holds at
$c=\max_{\T^m} F$ whenever $E_c^-=\varnothing$.
\end{itemize}
\end{thm}

\begin{thm}\label{thm:2}
For \eqref{eq:hj-intro}, we take $P=0$, $g(x)=\lb\in(0,1]$, $f(x)=V(\nu x)$ with nonconstant $V\in C(\T^n,\R)$ and $\nu\in\R^n$  non-resonant ($n\ge2$).  
\begin{itemize}
    \item[(i)] For almost every \(\nu\in\R^n\) and for every $V\in C^{0,\alpha}(\T^n)$ with $\alpha\in (0,1]$, there exists constants \(C=C(V,\nu)>0\) and \(\lambda_0>0\) such that the solution of \eqref{eq:hj-intro} satisfies, for $0<\lambda\leq \lambda_0$:
    \begin{equation}\label{eq:vanishing-rate}
        0\leq \lambda u_\lambda(x) + \overline{H}(0) \leq C \lambda ^{\frac{\alpha}{\alpha+n-1}}|\log\lambda|^{\frac{3\alpha(n-1)}{\alpha+n-1}} \qquad\text{for all}\;x\in \R. 
    \end{equation}
    
    \item[(ii)] If $\nu \in \R^n$ has Diophantine index $\sigma\geq n-1$, then 
    \begin{equation}\label{eq:vanishing-rate-sigma}
        0\leq \lambda u_\lambda(x) + \overline{H}(0) \leq C \lambda ^{\frac{\alpha}{\alpha+\sigma}}\qquad\text{for all}\;x\in \R. 
    \end{equation}
    As a consequence, if $\nu \in \R^n$ is {\bf badly approximable}, i.e., $\sigma=n-1$ (see Definition \ref{defn:dio}), then the log factor in \eqref{eq:vanishing-rate} can be removed: 
    \begin{equation}\label{eq:vanishing-rate-badly}
        0\leq \lambda u_\lambda(x) + \overline{H}(0) \leq C \lambda ^{\frac{\alpha}{\alpha+n-1}}\qquad\text{for all}\;x\in \R. 
    \end{equation}
    
    \item[(iii)] There exists $V\in C^{0,\alpha}(\T^n)$ such that, for almost every $\nu\in \R^n$, there exists a constant $C=C(\nu, \alpha,n)$ such that for sufficiently small $\lambda$ then
    \begin{equation}\label{eq:biglam}
        \max_{x\in \R} \big( \lambda u_\lambda(x) + \overline{H}(0)\big) \geq C \lambda^{\frac{\alpha}{\alpha+n-1}}.
    \end{equation}
    So the rate in \eqref{eq:vanishing-rate} is nearly optimal. 
\end{itemize}
\end{thm}
The ideas in both Theorem \ref{thm:1} and Theorem \ref{thm:2} can be combined into 
the following criterion on the existence of BUC correctors for \eqref{eq:hj-intro} in the
absence of discount:

\begin{cor}\label{cor:buc-existence}
Let $g\equiv 0$, $f(x)=F(\omega x)$ with $F\in C(\T^m)$ and
$\omega\in\R^m$ non-resonant. For $
\ol H(0):=\max_{\T^m}F$, the associated \eqref{eq:hj-intro} has a viscosity solution  $u\in\mathrm{BUC}(\R)$ (for $P=0$), 
if and only if the {\bf projected Mather set} $E:=\{x\in\R:f(x)=\ol H(0)\}
$ is relatively dense in $\R$
i.e., there exists $R>0$ such that
\[
E\cap[x-R,x+R]\ne\varnothing
\qquad\text{for all }x\in\R.
\]
\end{cor}

The next result concerns an inverse problem on the effective Hamiltonian, and it can be established in a wider context of  almost periodic functions (see  Definition \ref{defn:uap} for the characterization of the space $\mathrm{AP}(\R)$). In the quasi-periodic setting, such ergodic rigidity can be reinforced. We note that for $f\in \mathrm{AP}(\R)$,  the mean value $\mathcal{M}(f) = \lim_{T\to \infty}\frac{1}{2T}\int_{-T}^T f(x)\;dx$ is uniquely identified. If $f$ is quasi-periodic, namely $f(x) = F(\nu x)$ for $F\in C(\T^n)$ and non-resonant $\nu\in\R^n$, there holds $\mathcal{M}(f) = \mathcal{M}(F) := \int_{\T^n} F(\mathbf{x})\;d\mathbf{x}$.

\begin{thm}\label{thm:HbarInverse}  Suppose $g\equiv 0$ and $f_i\in \mathrm{AP}(\R)$  in \eqref{eq:hj-intro}, of which two effective Hamiltonians $\ol H_i(P)$ can be accordingly given ($i=1,2$). 
\begin{enumerate}[(i)]
    \item Let $f_1\equiv 0$. Assume that $\min \overline{H}_2 = 0$ and $\overline{H}_2(p^*) = \frac{1}{2}|p^*|^2$ for some $p^*>0$. Then $f_2\equiv 0$.

    \item $\overline{H}_1 \equiv \overline{H}_2$ if and only if $f_1,f_2$ have the same distribution, that is, 
    \begin{equation}\label{eq:same-dis} 
        \mathcal{M}(\phi\circ f_1) = \mathcal{M}(\phi\circ f_2)\qquad \text{for all}\; \phi \in C(\R).
    \end{equation}
    In particular, if $\overline{H}_1\equiv \overline{H}_2$ then $\inf_{\R} f_1 = \inf_\R f_2$ and $\sup_\R f_1 = \sup_\R f_2$.
    
    \item[(iii)] Let $f_i(x) =V_i(\nu_i x)$ where $V_i\in C(\T^n)$ and $\nu_i\in \R^n$ is nonresonant for $i=1,2$. Then 
	\begin{equation}\label{eq:Mkcheck}
		\overline{H}_1\equiv \overline{H}_2 \qquad\Longleftrightarrow\qquad
		\mathcal{M}(V_1^k) = 			\mathcal{M}(V_2^k) \qquad\text{for all}\; k=1,2,\ldots. 		
	\end{equation}	   

    \item[(iv)] We say a quasi-periodic function $f$ has $m$-mode of Fourier terms if 
    \begin{equation*}
    f(x) = a_0 + \sum_{j=1}^m a_j \cos(2\pi \lambda_j x + \phi_j), \qquad x\in \R
    \end{equation*}
	where $(\lambda_1,\ldots,\lambda_m)$ is a non-resonant vector in $\R^m$. If $f_1,f_2$ have $m$-mode, with corresponding coefficients $(a_0,a_1,\ldots, a_m)$ and $(b_0,b_1,\ldots, b_m)$, then $\overline{H}_1 \equiv \overline{H}_2$ if and only if $a_0 = b_0$ and $ (a_1, \ldots, a_m) =  (b_1, \ldots, b_m)$ up to a permutation $\pi:(1,2,\ldots, n)\to (1,2,\ldots, n)$.
    	
\end{enumerate}
\end{thm}

\begin{rmk}
\begin{itemize}
\item[(i)] Theorem \ref{thm:1} identifies an astonishing fact: For equation \eqref{eq:hj-intro} with quasi-periodic, degenrate discount, the uniqueness of solutions is totally decided by the ergodic properties of the potential function and the discount function. In the proof, sort of {\bf ordinal Mather measures} were used, which structurally are convex compositions of Dirac measures supported on $E_c^-$. As far as we know, there exists no PDE proofs or analytical ways could avoid such variational objects. 
\item[(ii)] Theorem \ref{thm:2} firstly gives a sharp quantitative estimate on the vanishing discount process in  the one-dimensional quasi-periodic setting, espically for the prototype systems proposed by \cite{lions_correctors_2003}. Such a result also disproves the convergence of $u_\lb$ as $\lb\rightarrow 0_+$ (which is available in the periodic setting due to \cite{davini_convergence_2016}), since \eqref{eq:biglam} allows typical examples of which the convergence rate of $|\lb u_\lb+\ol H(0)|$ is  strictly slower than $O(\lb)$. 
\item[(iii)] Similar consideration as Theorem \ref{thm:HbarInverse} was obtained by \cite{luo_inverse_2016} for periodic Hamiltonians. In our almost periodic case, we figure out a {\bf distributional equivalence} as in \eqref{eq:same-dis}, which is different from the diagnosis in \cite{luo_inverse_2016}. Even though, the topological structure of any equivalent class in the space of almost periodic functions is hard to identified. 
\item[(iv)] As a straightforward generalization of Theorem \ref{thm:HbarInverse}, we can replace     $H(x,p)$ to a form $h(p)+f(x)$, where $h\in C(\R,[0,+\infty)$ is convex, coercive and satisfies the followings:
\begin{itemize}
\item  $\inf_\R h=0$ with the onlu minimizer $p=0$. 
\item  $h(p)$ is {\bf strongly superlinear}, in the sense that for some $a\geq 0$ and all $k\in \N$, there holds
    \begin{equation}
        \lim_{x\longrightarrow +\infty} \frac{\psi^{(k)}(x)}{\psi^{(k-1)}(x)} = 0,
    \end{equation}
    where $\psi=\psi^{(0)}:=(h|_{[a,+\infty)})^{-1}$ and $\psi^{(k)}$ denotes the $k$-th derivative of $\psi$. Then  Theorem \ref{thm:HbarInverse}  are still available (see Theorem \ref{thm:generalInverse} for more details). 
\end{itemize}
\end{itemize}
\end{rmk}


\subsection*{Organization of the Paper}
In Section~\ref{s-pre}, we present some preliminary conclusions about almost periodic functions and quasi-periodic functions. In Section~\ref{s2}, we proove Theorem \ref{thm:1}. In Section~\ref{s3}, we proove Theorem \ref{thm:2} and Corollary \ref{cor:buc-existence}. In Section~\ref{s4}, we prove Theorem \ref{thm:HbarInverse}.

\subsection*{Acknowledgments}  
The authors are grateful to the hospitality of VIASM, Hanoi, where the original motivation of this work was established during their visit in June 2026. J. Zhang and G. Liu are supported by the National Key R\&D Program of China (No. 2022YFA1007500) and the National Natural Science Foundation of China (No. 12231010, 12571207). S. Tu acknowledges the support from AMS-Simons Travel Grant 2026. 

\subsection*{Statements and Declarations} The authors declare no competing interests, and no data were generated or analyzed in this study. 

\subsection*{Generative AI disclosure}
The authors conceived, developed, and established all core ideas in this work. 
The authors declare the ownership of the main ideas and admit the assistance of 
ChatGPT 6.1 Sol in computing the precise values of the rate of convergence, and with polishing the writing.

\section{Preliminary: almost-periodic and quasi-periodic functions}\label{s-pre}

\begin{defn}\label{defn:uap} Let $f\in \mathrm{BUC}(\mathbb{R})$. We say that $f$ is \emph{uniformly almost periodic} if it satisfies any of the following three equivalent conditions:
\begin{enumerate}[(i)]
    \item  (Bochner) The family of functions $\{f(\cdot + h): h\in \mathbb{R}\}$ is relatively compact in $\mathrm{BUC}(\mathbb{R})$. 

    \item (Bohr) For every $\varepsilon>0$, the set of $\varepsilon$-periods
    \[
    E(\varepsilon,f):=\bigl\{\tau\in\mathbb{R}:\|f(\cdot+\tau)-f\|_\infty<\varepsilon\bigr\}
    \]
    is \emph{relatively dense} in $\mathbb{R}$: there exists $l_\varepsilon(f)>0$ such that every interval of length $l_\varepsilon(f)$ meets $E(\varepsilon,f)$. We call $l_\varepsilon(f)$ an \emph{inclusion length} for $E(\varepsilon,f)$.

    \item  The function $f$ is the uniform limit of a sequence of trigonometric polynomials.
\end{enumerate}
The set of such functions is denoted by $\mathrm{AP}(\mathbb{R})$. We say that $f$ is quasi-periodic (a subset of almost-periodic) if there exist $F\in C(\T^n)$ and a non-resonant vector $\nu\in \R^n$ such that $ f(x) = F(\nu x)$ for $x\in \R$. 
\end{defn}

Quasi-periodic functions are almost-periodic.
We refer to \cite{bohr_almost_periodic_1947, katznelson_introduction_2004,hu_polynomial_2025} for the following properties.

\begin{lem}[Basic properties of $\mathrm{AP}(\R)$] \label{lem:basicAPR} 
Let $f\in \mathrm{AP}(\R)$.
    \begin{enumerate}
        \item[(i)] $f\in \mathrm{BUC}(\R)$ and  the mean value exists
        \begin{equation*}
            \mathcal{M}(f): = \lim_{T\to \infty}\frac{1}{T}\int_0^T f(x)\;dx = \lim_{T\to    -\infty}\frac{1}{T}\int_{-T}^0 f(x)\;dx = \lim_{T\to \infty}\frac{1}{2T}\int_{-T}^T f(x)\;dx. 
        \end{equation*}
        
        \item[(ii)] If $f\geq 0$ then $\mathcal{M}(f)>0$ except when $f\equiv 0$.
        
        \item[(iii)] If $f$ is quasi-periodic, that is $f(x) = F(\omega x)$ for $x\in \R$ for $\omega=(\omega_1,\ldots, \omega_n)\in \R^n$ is non-resonant, $F\in C(\T^n)$, then 
    \begin{equation*}
        \mathcal{M}(f) = \int_{\T^n} F(x)\;dx, \qquad 
        \sup_{\R} f = \max_{x\in \mathbb{T}^n} F(x), 
        \qquad
        \inf_{\R} f = \min_{x\in \mathbb{T}^n} F(x). 
    \end{equation*}
    \item[(iv)] Let $a = \inf_\R f$ and $b = \sup_\R f$. There exists a unique probability Borel measure $\mu_f$ on $\R$ where $\mathrm{supp}(\mu_f)\subset [a,b]$ such that
    \begin{equation}\label{eq:rep-measures}
        \mathcal{M}(\phi\circ f) = \int_a^b \phi(\alpha)\;d\mu_f(\alpha) \qquad\text{for all}\;\phi\in C([a,b]).
    \end{equation}
    We call $\mu_f$ the distribution measure of $f$. 
    \item[(v)] Assume that $f$ is quasi-periodic, namely, 
    $f(x)=F(\nu x)$ for some $F\in C(\T^n)$, $n\geq 2$, $\nu\in\R^n$ is non-resonant and further that $0\leq F\leq \Lambda$. Then 
    \begin{equation*}
         \mathcal{M}(\phi\circ f) = -\int_0^\infty \phi(\alpha)\; d\lambda_f(\alpha), \qquad \phi \in C([0,\Lambda];[0,\infty))
    \end{equation*}
    where $\lambda_f(\alpha) := \mathcal{L}_{\T^n}(\{x\in \T^n: f(x) > \alpha\})$. 
    \end{enumerate}
\end{lem}
\begin{proof} We give the proof for (iv) and (v) only, as other parts are standard from \cite{bohr_almost_periodic_1947, katznelson_introduction_2004,hu_polynomial_2025}. It is clear that $\phi\circ f\in \mathrm{AP}(\R)$ if $f\in \mathrm{AP}(\R)$ and  $\phi\in C(\R)$. Furthermore, if $\phi\geq 0$ then $\phi\circ f \geq 0$, and thus $\mathcal{M}(\phi\circ f) >0$ unless $\phi\circ f \equiv 0$. Thus, the operator $ \mathcal{M}_f: C_c^\infty(\R) \to \R$ that maps $\mathcal{M}_f(\phi) = \mathcal{M}(\phi\circ f)$ is linear and non-negative. By Rieze's Representation Theorem (see e.g., \cite[Theorem 1.39]{evans_measure_2015}), there exists a unique nonnegative Radon measure $\mu_f$ on $\R$ such that
\begin{equation*}
    \mathcal{M}(\phi\circ f) = \int_{\R } \phi(\alpha) d\mu_f(\alpha), \qquad \phi\in C_c^\infty(\R). 
\end{equation*} 
We see that $\mathrm{supp}(\mu_f)\subset [\inf_\R f,\sup_\R f]$ and $\mu_f(\R) = 1$, thus $\mu_f$ is a probability measure, and furthermore by approximation $\mathcal{M}(\phi\circ f) = \int_a^b \phi\;d\mu_f$ for $\phi\in C_c(\R)$.
Thus \eqref{eq:rep-measures} follows. 

For (v), we see that $\lambda_f$ is decreasing and right continuous, $\lambda_f(0) = 1$ and $\lambda_f(\alpha) = 0$ for all $\alpha\geq \Lambda$. Hence $\lambda_f$ defines a negative probability Borel measure $\nu_f = d\lambda_f$ on $(0,\infty)$ such that
    $\nu_f((a,b]) = \lambda_f(b) - \lambda_f(a)$ for $0<a<b$, 
    and in the Lebesgue--Stieltjes sense,
    \begin{equation*}
         \mathcal{M}(\phi\circ f) = \int_{\T^n} \phi\circ f\;d\mathcal{L}_{\T^n}(x) = -\int_0^\infty \phi(\alpha)\; d\lambda_f(\alpha), \qquad \phi \in C([0,\Lambda];[0,\infty)). 
    \end{equation*}
    Setting $\mu_f=d(1-\lambda_f)$ yields the desired distribution measure.
\end{proof}

\begin{defn}[Diophantine frequency]\label{defn:dio}
\(\omega\in\mathbb R^n\) is called {\bf Diophantine} of an {\bf index} \(\sigma>0\) if there exists \(C_\omega>0\) such that
\begin{equation}\label{eq:diophan}
	| k\cdot \omega | \geq C_\omega |k|^{-\sigma} 
	\quad \text{for all } k \in \mathbb{Z}^n \backslash \{0\}.   
\end{equation}
We say that $\omega$ has {\bf exact} Diophantine index \(\sigma\) if there exists \(k_j\in\mathbb Z^n\) with \(|k_j|\to\infty\) such that
\begin{equation}\label{eq:exactDio}
	C_\omega |k_j|^{-\sigma}\le |k_j\cdot\omega|
	\leq \widehat C_\omega |k_j|^{-\sigma}.
\end{equation}
We denote by $\mathcal{D}(\sigma, C_\omega, n)$ the set of all Diophantine frequencies satisfying \eqref{eq:diophan}. As is proved in \cite{JurgenKAM1999}, $\sigma\geq n-1$. For $\sigma>n-1$, almost every $\om\in\R^n$ belongs to $\cD(\sigma, C_\om,n)$ for a suitably small $C_\om>0$. If $\sigma=n-1$, we call such $\om$ {\bf badly approximable} and the set $\mathcal{D}(n-1, C_\om,n)$ of all such frequencies has measure zero, but its Hausdorff dimension could tend to $n$ as $C_\om\rightarrow 0^+$.
\end{defn}
When $f$ is quasi-periodic, we can obtain a bound on its inclusion interval $\ell_\varepsilon$ with respect to $\varepsilon$. It is convenient to reduce $\nu\in \R^n$ to $\nu = (\omega,1)$ where $\omega\in \R^{n-1}$. If $\nu = (\nu_1,\ldots,\nu_n)$ with $\nu_n\neq 0$ and $f(x) = F(\nu x)$, we define $\tilde{f}(x) = F(\omega x, x)$ for $x\in \R$ where $\omega = \left(\omega_1,\ldots,\omega_{n-1}\right) = \nu_n^{-1}(\nu_1,\ldots, \nu_{n-1})$. 
Then it is clear that if $T$ is an $\varepsilon$-period of $\tilde f$, then $\frac{T}{\nu_n}$ is an $\varepsilon$-period of $f$. 

In what follows, we record some bounds on $\ell_\varepsilon$ in terms of $\varepsilon$. 

\begin{prop} \label{prop:l-eps-nD} \quad 
\begin{itemize}
    \item[(i)] There exists a set $\Omega_n\subset\R^n$ of full measure such that, if $\nu\in \Omega_n$, $F\in C^{0,\alpha}(\T^n)$ and $f(x) = F(\nu x)$ for $x\in \R$, then there exists $C = C(\omega, F)$ such that
    \begin{equation*}
        \ell_\varepsilon(f) \leq C\varepsilon^{-\frac{n-1}{\alpha}}|\log \varepsilon|^{3(n-1)}.
    \end{equation*}
    
    \item[(ii)] If $\omega\in \R^n$ has Diophantine index $\sigma \geq n-1$, $F\in C^{0,\alpha}(\T^n)$ and $f(x) = F(\nu x)$ for $x\in \R$, then there exists $C = C(n,\nu,[F]_{0,\alpha})$ such that
    \begin{equation*}
        \ell_\varepsilon(f) \leq C\varepsilon^{-\frac{\sigma}{\alpha}}.
    \end{equation*}
\end{itemize}
\end{prop}
\begin{proof} The proof of the first part (i) is given in \cite{rynne_fractal_1998}. 
For (ii), we note that the case $n=2$ has been given in \cite{naito_fractal_1996}. For the general case, we employ a result from \cite{bourgain_distribution_1998} (see also \cite{bounemoura_ergodization_2016}).
For $\tau \in \R$, choose $m\in \Z^n$ such that $\tau \nu = m +h_\tau$ and $|h_\tau| = \mathrm{dist}_{\T^n}(\tau \nu, 0)$. Then
\begin{align*}
    |f(x+\tau) - f(x)| 
    &= |F(\nu x + \nu \tau) - F(\nu x)| \\
    &= |F(\nu x + h_\tau) - F(\nu x)| \leq [F]_{C^{0,\alpha}}|h_\tau|^\alpha = [F]_{C^{0,\alpha}}\mathrm{dist}_{\T^n}(\nu \tau, 0)^\alpha .
\end{align*}
Therefore, if 
\begin{equation*}
    \mathrm{dist}_{\T^n}(\nu \tau,0) < r = [F]_{C^{0,\alpha}}^{-1}\varepsilon^{1/\alpha}
\end{equation*}
then $\tau$ is an $\varepsilon$-period. The problem of estimating $\ell_\varepsilon$ reduces to finding $T>0$ such that
\begin{equation}\label{eq:findT}
    \text{every interval $[a,a+T]$ contains $\tau$ such that $\tau \nu \in B(0,r)$ in $\T^n$. }
\end{equation}
We can use the notion of $r$-dense to describe this property.
A set $E\subset\T^n$ is called $r$-dense in $\T^n$ if for every $x \in \T^n$ there exists $y\in E$ such that $|y-x|\leq r$.
For $r>0$, we call $T_\nu(r)$ the $r$-ergodization time of the flow $(t,x)\mapsto x+t\nu$, which is defined by
\begin{equation*}
    T_\nu(r) = \min\big\{T>0: \{t\nu: 0\leq t\leq T\}\;\text{is}\;r\text{-dense in}\;\T^n\big\}.
\end{equation*}
We show that $T = T_\nu(r)$ yields the required property \eqref{eq:findT}. Indeed, for $a\in \R$, there exists $t\in [0,T]$ such that $\mathrm{dist}((a+t)\nu, 0) = \mathrm{dist}(t\nu, -a\nu) \leq r$.
Thus $a+t\in [a,a+T]$ is an $\varepsilon$-period and hence we can choose $T=T_\nu(r)$. By \cite{bourgain_distribution_1998} or \cite[Theorem 1]{bounemoura_ergodization_2016}, we have
\begin{align*}
    \ell_\varepsilon(f) \leq T_\nu(r) \leq C(n,\nu) r^{-\sigma} = \frac{C(n,\nu)}{[F]_{C^{0,\alpha}}}\varepsilon^{-\sigma/\alpha}.
\end{align*}
The proof is complete.
\end{proof}

\subsection{Equi-distributed sequences}

We recall the following notion of an equi-distributed sequence, and refer the readers to \cite{kuipers_uniform_1974} for more information. We mostly use the fact that, if $\omega \in \R^{n-1}$ is such that $\nu = (\omega, 1) \in \R^n$ is non-resonant, then $\{k\omega\}_{k\in \Z}$ mod $\Z^{n-1}$ is equi-distributed modulo $1$ in $\R^{n-1}$ (see \cite[Example 6.1]{kuipers_uniform_1974}). 

\begin{defn}\label{defn:equi-distributed} Let $(\mathbf{x}_n)_{n\in \N}$ be a sequence in $\R^n$. We denote by $A(E;N) = \#\{\mathbf{x}_n\in E: 1\leq n\leq N\}$ for $E\subset [0,1)^n$.
The sequence $(\mathbf{x}_n)_{n\in \N} \subset \R^n$ is \emph{equi-distributed} modulo $1$ in $\R^n$ if
\begin{align*}
    \lim_{N\to \infty} \frac{A([\mathbf{a}, \mathbf{b});N)}{N}  = \prod_{i=1}^n (b_i-a_i) \qquad\text{for any}\quad [\mathbf{a},\mathbf{b}) \subset [0,1)^n,
\end{align*}
where $\mathbf{a} = (a_1,\ldots,a_n)$ and $\mathbf{b} = (b_1,\ldots, b_n)$. 
\end{defn}

\section{A comparison principle for Hamilton--Jacobi equations with quasi-periodic discount}\label{s2}

Let $m,n\ge1$,  $F\in C(\T^m,\R)$ and
$G\in C(\T^n,\R)$, where $G\ge0$, $\min_{\T^n}G=0$ and
$G\not\equiv0$. Fix two non-resonant frequencies $\omega\in\R^m$, $\nu\in\R^n$, and assume
the \emph{jointly non-resonant} condition:
\begin{equation}\label{eq:joint-nr}
k\cdot\omega+\ell\cdot\nu\ne0
\quad\text{for every }(k,\ell)\in\Z^{m+n}\setminus\{\bf 0\}.
\end{equation}
In this section we consider the Hamiltonian
\begin{equation}\label{eq:ham}
	H(x,p,r)=\frac12|p|^2+F(\omega x)+G(\nu x)r, \quad(x,p,r)\in\R^3.
\end{equation}
Under assumption ~\eqref{eq:joint-nr}, the Kronecker flow
$x\mapsto(\omega x,\nu x)$ is dense and uniquely ergodic on
$\T^{m+n}$. 
We seek pairs $(u_c,c)\in C(\R,\R)\times\R$ for which
\begin{equation}\label{eq:hj}
	H\big(x,u_c'(x),u_c(x)\big)=c,\quad x\in\R,
\end{equation}
is solvable in the viscosity sense. There are two issues: identifying the admissible values of $c\in\R$ and understanding the possible multiplicity of solutions caused by the degeneracy of the nonnegative coefficient $G(\nu x)$. For each $\theta\in\R$, let $c(\theta)$ be the least constant for which
\begin{equation}\label{eq:theta}
	H(x,\psi_\theta'(x),\theta)\leq c(\theta),\quad x\in\R,
\end{equation}
admits a viscosity subsolution. Define $\cC:=\{c(\theta):\theta\in\R\}$ and denote its interior by $\mathring{\cC}$. This is similar to the consideration in \cite{liu_quantitative_2026}. 

\begin{lem}\label{lem:admis-erg} We have
\begin{equation*}
	\cC=\left[\max_{\T^m}F,+\infty\right).
\end{equation*}
Furthermore, for every $c\in\cC$, equation~\eqref{eq:hj} admits a viscosity
solution $u_c\in\mathrm{BUC}(\R)$. At the boundary $c=\max_{\T^m}F$, the construction gives $u_c\ge0$, though the constant subsolution need not be strict.
\end{lem}
\begin{proof}
We proceed in three steps.

\underline{Step 1: }
Fix \(\theta \in \mathbb{R}\) and consider the frozen Hamiltonian
\[
H_{\theta}(x,p) := H(x,p,\theta) = \frac12 |p|^2 + F(\omega x) + G(\nu x)\theta .
\]
The inequality \(H_{\theta}(x,d\psi_{\theta}) \le c\) admits a viscosity subsolution if and only if \(c \ge \sup_{x\in\mathbb{R}} \bigl( F(\omega x) + G(\nu x)\theta \bigr)\), because a viscosity subsolution is locally Lipschitz by coercivity, the inequality holds at almost every differentiability point, and continuity implies $F(\omega x)+G(\nu x)\theta\le c$ everywhere; taking \(\psi_{\theta}\equiv0\) gives the sharp constant
\[
c(\theta) := \sup_{x\in\mathbb{R}} \bigl( F(\omega x) + G(\nu x)\theta \bigr).
\]
By the joint non-resonance assumption~\eqref{eq:joint-nr},
the orbit $\{(\omega x,\nu x)\bmod\Z^{m+n}:x\in\R\}$ is
dense in $\T^{m+n}$. Hence
\[
\begin{aligned}
c(\theta)&=\sup_{x\in\R}\bigl(F(\omega x)+\theta G(\nu x)\bigr)\\
&=\max_{a\in\T^m}F(a)+\max_{b\in\T^n}\theta G(b).
\end{aligned}
\]
Since $G\ge0$, $\min G=0$ and $G\not\equiv0$,
\[
c(\theta)=\begin{cases}
\max_{\T^m}F,&\theta\le0,\\
\max_{\T^m}F+\theta\max_{\T^n}G,&\theta\ge0.
\end{cases}
\]
Thus $\cC=[\max_{\T^m}F,+\infty)$.
Moreover $c(\theta)$ is nondecreasing, convex and Lipschitz.

\underline{Step 2:}
Take $c\in\cC$, i.e.\ $c\ge\max_{\T^m}F$ (Step~1).  By Step~1,
$c(\theta)=\max_{\T^m}F$ for $\theta\le 0$, while
$c(\theta)=\max_{\T^m}F+\theta\,\max_{\T^n}G$ for $\theta\ge 0$; as
$\theta\mapsto c(\theta)$ is continuous and nondecreasing with
$\lim_{\theta\to+\infty}c(\theta)=+\infty$, we may fix
$\theta_-,\theta_+\in\R$ with
\[
c(\theta_-)\le c<c(\theta_+),\qquad \theta_-<\theta_+.
\]
For $c>\max_{\T^m}F$, the first inequality can be made strict.
For $c=\max_{\T^m}F$, take $\theta_-=0$ (so that $c(\theta_-)=c$) and any $\theta_+>0$. Set
\[
\varepsilon:=\frac{c(\theta_+)-c}{2}>0.
\]

\noindent\textbf{(1) A bounded subsolution.}  The constant function
$u_1\equiv\theta_-$ belongs to ${\rm BUC}(\R,\R)$.  By the definition of
$c(\theta_-)$ in Step~1, for every $x\in\R$,
\[
H(x,0,u_1(x))=F(\omega x)+G(\nu x)\,\theta_-
\le \sup_{x\in\R}\bigl(F(\omega x)+G(\nu x)\,\theta_-\bigr)=c(\theta_-)\le c,
\]
so $u_1$ is a classical, hence viscosity, subsolution of
\eqref{eq:hj}. The subsolution is strict when $c>\max_{\T^m}F$. At $c=\max_{\T^m}F$, $u_1\equiv0$ is a (generally non-strict) subsolution.

\noindent\textbf{(2) A bounded supersolution.}  Freeze the third
argument at $\theta_+$ and consider the Hamiltonian
\[
\wt H(x,p):=H(x,p,\theta_+)=\frac12|p|^2+F(\omega x)+G(\nu x)\,\theta_+,
\]
whose critical value is $c(\theta_+)$ by Step~1.  For the frozen
quasi-periodic Hamiltonian $\wt H$ on the non-compact line, almost-periodic Hamilton--Jacobi theory yields, for every $\varepsilon>0$, an $\varepsilon$-almost
corrector at level $c(\theta_+)$, i.e.\ a globally Lipschitz
$w\in{\rm BUC}(\R,\R)$ satisfying, in the viscosity sense,
\[
c(\theta_+)-\varepsilon\;\le\;\wt H(x,dw(x))\;\le\;
c(\theta_+)+\varepsilon\qquad(x\in\R),
\]
(see~\cite{Ishii_almost_periodic_1999} for the definition of  almost-periodic approximate correctors); we apply it with the fixed $\varepsilon$ above.  As $w$ is
bounded, $m:=\inf_{\R}w\in\R$; define
\[
u_2(x):=w(x)+\bigl(\theta_+-m\bigr),\qquad x\in\R.
\]
Then $u_2\in{\rm BUC}(\R,\R)$ and, since $w(x)-m\ge0$ and
$\theta_+>\theta_-$,
\[
u_2(x)=w(x)-m+\theta_+\;\ge\;\theta_+\;>\;u_1(x),\qquad x\in\R.
\]
We claim that $u_2$ is a viscosity supersolution of \eqref{eq:hj}.
Let $\varphi\in C^1(\R)$ touch $u_2$ from below at $x_0$, i.e.\
$\varphi(x_0)=u_2(x_0)$ and $\varphi\le u_2$ in a neighbourhood of
$x_0$, and put $\psi:=\varphi-(\theta_+-m)$.  Then $\psi(x_0)=w(x_0)$
and $\psi\le w$ near $x_0$, so $\psi$ touches $w$ from below at $x_0$.
Because $w$ is an $\varepsilon$-almost corrector it is in particular a
viscosity supersolution of $\wt H(x,d\psi)\ge c(\theta_+)-\varepsilon$,
whence $\wt H(x_0,\psi'(x_0))\ge c(\theta_+)-\varepsilon$.  Now
\[
\begin{aligned}
H(x_0,\varphi'(x_0),u_2(x_0))
&=\tfrac12|\varphi'(x_0)|^2+F(\omega x_0)+G(\nu x_0)\,u_2(x_0)\\
&=\Bigl(\tfrac12|\psi'(x_0)|^2+F(\omega x_0)+G(\nu x_0)\,\theta_+\Bigr)\\
&\qquad\qquad +G(\nu x_0)\,\bigl(u_2(x_0)-\theta_+\bigr)\\
&=\wt H(x_0,\psi'(x_0))+G(\nu x_0)\,\bigl(w(x_0)-m\bigr)\\
&\ge c(\theta_+)-\varepsilon=\frac{c+c(\theta_+)}2\ge c,
\end{aligned}
\]
the last step using $G\ge0$ and $w(x_0)-m\ge0$.  Hence $u_2$ is a
bounded, uniformly continuous viscosity supersolution of \eqref{eq:hj}
with $u_2\ge u_1$ on $\R$.

\smallskip
\underline{Step 3:} (Perron's method.)  Define the class
\[
\cF:=\bigl\{\,\omega\in{\rm BUC}(\R,\R)\mid u_1\le\omega\le u_2,\;
\omega\text{ is a viscosity subsolution of }\eqref{eq:hj}\,\bigr\}.
\]
The set $\cF$ is nonempty ($u_1\in\cF$) and bounded above by $u_2$.
By Perron's method for Hamilton--Jacobi equations with coercive
Hamiltonians on possibly unbounded domains (see~\cite{ishii_perrons_1987}), the
upper envelope
\[
u(x):=\sup\bigl\{\,\omega(x):\omega\in\cF\,\bigr\},\qquad x\in\R,
\]
is the maximal element of $\cF$ and is a viscosity solution of
\eqref{eq:hj}; in particular $u_1\le u\le u_2$ on $\R$.  It remains to
check $u\in{\rm BUC}(\R,\R)$.  For any $\omega\in\cF$, at every point of
differentiability the subsolution inequality for \eqref{eq:hj} yields
\[
\frac12|\omega'(x)|^2\le c-F(\omega x)-G(\nu x)\,\omega(x)
\le \underbrace{c+\max_{\T^m}|F|+\max_{\T^n}|G|\cdot B}_{:={L^2}/{2}},
\]
where $B:=\max\{|\theta_-|,\ \sup_{\R}|u_2|\}<\infty$, the bound being
uniform in $\omega\in\cF$ because $u_1\le\omega\le u_2$ and $u_2$ is
bounded.  Since viscosity subsolutions of coercive Hamilton--Jacobi
equations are locally Lipschitz, each $\omega\in\cF$ is in fact
$L$-Lipschitz on $\R$, and so is $u=\sup_{\cF}\omega$.  Thus $u$ is
globally Lipschitz, in particular $u\in{\rm BUC}(\R,\R)$, and solves
\eqref{eq:hj}. At the boundary $c=\max_{\T^m}F$, our choice
$u_1\equiv0$ ensures $u\ge0$, but the strict gap
$c-c(\theta_-)>0$ available in the interior is lost.
This completes the proof.
\end{proof}

\begin{defn}
For any $\mathrm{BUC}$ viscosity solution $u$ of~\eqref{eq:hj}, set
\[
H_u(x,p):=\frac12p^2+F(\omega x)+G(\nu x)u(x),\qquad
L_u(x,q):=\frac12q^2-F(\omega x)-G(\nu x)u(x).
\]
\end{defn}

The coercivity of $H_u$ implies that $u$ is globally Lipschitz. Since $H_u(x,u'(x))=c$ a.e., by continuity we have $F(\omega x)+G(\nu x)u(x)\le c$ for all $x\in\R$. In particular,
\begin{equation}\label{eq:sq-action}
(L_u+c)(x,q)=\frac12q^2+c-F(\omega x)-G(\nu x)u(x)\ge0.
\end{equation}
The Lax--Oleinik representation for $H_u$ reads
\begin{equation}\label{eq:opti-cont}
u(x)=\inf_{\substack{\gamma\in AC([-t,0];\R)\\\gamma(0)=x}}
\left\{u(\gamma(-t))+\int_{-t}^0(L_u+c)(\gamma(s),\dot\gamma(s))\,ds\right\},\qquad t>0.
\end{equation}
Indeed, the value function on the right solves $U_t+H_u(x,U_x)=c$ with initial datum $u$ (see~\cite{bardi_optimal_1997}), and $U(t,x)=u(x)$ is its unique BUC viscosity solution on each finite time strip. Here the potential in $H_u$ is bounded and uniformly continuous; no differentiability in $x$ is required for this representation.

\begin{defn}
	We call $\gamma:(-\infty,0]\to\R$ a \emph{backward calibrated curve} for $u$ if $\gamma$ is locally absolutely continuous and
\begin{equation}\label{eq:calibration}
	u(\gamma(b))-u(\gamma(a))=\int_a^b\big( L_u(\gamma(s),\dot\gamma(s)) + c\big)\,ds, \qquad a<b\leq 0.
\end{equation}
\end{defn}
Following the variational construction of \cite[Proposition 3.3]{fathi_weak_2007}, one can obtain such a curve ending at any $x\in\R$. We briefly give the argument since $H_u$ need not be smooth in $x$. For each $t>0$ the infimum in~\eqref{eq:opti-cont} is attained: a minimizing sequence with fixed endpoint has bounded $W^{1,2}$ norm, and the action is lower semicontinuous under uniform convergence of curves and weak convergence of their velocities in $L^2$. By~\eqref{eq:opti-cont}, a minimizer $\gamma_t$ satisfies~\eqref{eq:calibration} on every subinterval of $[-t,0]$. Writing $K=\operatorname{Lip}(u)$, we have for $-t\le a<b\le0$
\[
\frac12\int_a^b|\dot\gamma_t|^2\,ds
\le u(\gamma_t(b))-u(\gamma_t(a))
\le K\sqrt{b-a}\left(\int_a^b|\dot\gamma_t|^2\,ds\right)^{1/2}.
\]
Hence $|\gamma_t(b)-\gamma_t(a)|\le2K(b-a)$. Since $\gamma_t(0)=x$, a diagonal argument as $t\to+\infty$ yields a locally uniform limit $\gamma$ on $(-\infty,0]$ with $\gamma(0)=x$. On each compact subinterval, lower semicontinuity of the action gives the inequality $\ge$ in~\eqref{eq:calibration}, while~\eqref{eq:opti-cont} gives the reverse inequality. Thus $\gamma$ is calibrated by $u$.

\begin{lem}\label{lem:cal-regularity}
Let $u\in\mathrm{BUC}(\R)$ be a viscosity solution of~\eqref{eq:hj} and $\gamma:s\in(-\infty,0]\rightarrow\R$ be a backward calibrated curve for $u$, then 
\begin{equation}\label{eq:cal-energy}
d_xu(\gamma(s))=\dot\gamma(s) 
\end{equation}
for a.e. $s\in(-\infty,0]$ and $u\circ\gamma$ is non-decreasing in $s$. Consequently,  $\gamma:(-\infty,0]$ is actually uniform Lipschitz with 
\[
\int_{-\infty}^0|\dot\gamma(s)|^2\,ds\le\operatorname{osc}_{\R}u.
\]
\end{lem}
\begin{proof}
Since  $u:\R\rightarrow\R$ is uniformaly Lipschitz, then $H_u(x,u'(x))=c$ holds for a.e. $x\in\R$. Since $\gamma$ is differetiable for a.e. $s\in(-\infty,0]$, then taking the derivative with respect to (using \cite[Proposition 2.4]{ishii_asymptotic_2008}) $s$ on both sides of \eqref{eq:calibration} we conclude 
\begin{equation*}
\begin{aligned}
	\frac{d}{ds}u(\gamma(s))&= du(\gamma(s))\cdot \dot\gamma(s)=L_u(\gamma(s),\dot\gamma(s))+c\\
	&=L_u(\gamma(s),\dot\gamma(s))+H_u\Big(\gamma(s), du(\gamma(s))\Big)
	=\frac{|du(\gamma(s))|^2}{2}+\frac{|\dot\gamma(s)|^2}{2}\geq 0
\end{aligned}
\end{equation*}
for a.e. $s\in(-\infty,0]$. Therefore, \eqref{eq:cal-energy} follows and $u\circ\gamma$ is non-decreasing. Since $\gamma$ is now a Lipschitz curve in $\R$, if it is not monotone, there  exist $s_1<s_2<s_3\le0$ such that
\begin{equation*}
	\gamma(s_2)>\max\{\gamma(s_1),\gamma(s_3)\}
	\quad\text{or}\quad
	\gamma(s_2)<\min\{\gamma(s_1),\gamma(s_3)\}.
\end{equation*}
By continuity, in either case there exist
$t_1\in[s_1,s_2)$ and $t_2\in(s_2,s_3]$ such that
\[
\gamma(t_1)=\gamma(t_2)\ne\gamma(s_2).
\]
It follows from~\eqref{eq:cal-energy} that
\[
\int_{t_1}^{t_2}|\dot\gamma(s)|^2\,ds
=u(\gamma(t_2))-u(\gamma(t_1))=0, 
\]
which implies $\gamma$ is constant on
$[t_1,t_2]$, contradicting with 
$\gamma(s_2)\ne\gamma(t_1)$.
Therefore, $\gamma$ is monotone. The last part of the assertion is from 
\begin{equation*}
	\int_{-\infty}^0 
	\Big( L_u(\gamma(s),\dot\gamma(s))+c\Big) ds=\int_{-\infty}^0|\dot\gamma(s)|^2\,ds\le\limsup_{b\rightarrow-\infty} [u(\gamma(b))-u(\gamma(0))]\le\operatorname{osc}_{\R}u.
\end{equation*}
The proof is complete.
\end{proof}

\begin{lem}\label{lem:lose-no}
Let $F\in C(\T^m,\R)$, $G\in C(\T^n,\R)$ with $\min_{\T^n}G=0$ and $G\not\equiv0$, and suppose $(\omega,\nu)$ satisfies~\eqref{eq:joint-nr}. For $c\ge\max_{\T^m}F$, let $u\in\mathrm{BUC}(\R)$ be a viscosity solution of~\eqref{eq:hj}. Every backward calibrated curve $\gamma$ of $u$ is bounded and has a finite limit
\[
x_\gamma:=\lim_{s\to-\infty}\gamma(s)\in\R.
\]
Moreover,
\begin{equation}\label{eq:cal-endpoint}
F(\omega x_\gamma)+G(\nu x_\gamma)u(x_\gamma)=c,\qquad
\frac1T\int_{-T}^0\delta_{(\gamma(s),\dot\gamma(s))}\,ds\rightharpoonup\delta_{(x_\gamma,0)}
\end{equation}
as $T\to+\infty$. In particular,
\begin{equation}\label{eq:no-escape-cal}
\lim_{R\to\infty}\limsup_{T\to\infty}\frac1T\mathcal L^1\{s\in[-T,0]:|\gamma(s)|>R\}=0.
\end{equation}
Here and in the sequel, $\mathcal L^1$ denotes the Lebesgue measure on $\R$.
\end{lem}
\begin{proof}
By Lemma~\ref{lem:cal-regularity}, $\gamma$ is monotone. Suppose $\gamma$ is unbounded. Without loss of generality we assume $\gamma(s)\to+\infty$ as $s\to-\infty$ (otherwise replace $x$ by $-x$). Then $u$ is nonincreasing on $[\gamma(0),+\infty)$ by~\eqref{eq:cal-energy}. In particular,
\[
u_\infty:=\lim_{x\to+\infty}u(x)\quad\text{exists},\qquad
\int_{x_0}^{+\infty}|u'(x)|\,dx<+\infty,
\]
where $x_0\ge\gamma(0)$.

First suppose $c>\min_{\T^m}F$. Choose $\varepsilon>0$ such that $A:=\{a\in\T^m:F(a)<c-2\varepsilon\}$ is nonempty, and let $B:=\{b\in\T^n:G(b)\|u\|_\infty<\varepsilon\}$. Since $\min_{\T^n}G=0$, $B$ is nonempty as well. Set
\[
S:=\{x>x_0:(\omega x,\nu x)\in A\times B\}.
\]
By~\eqref{eq:joint-nr}, the Kronecker flow on $\T^{m+n}$ is uniquely ergodic with respect to the normalized Haar measure. As $A\times B$ is open and nonempty, take a nonzero $\varphi\in C(\T^{m+n})$ with $0\le\varphi\le1$ and $\operatorname{supp}\varphi\subset A\times B$. Since $\varphi(\omega x,\nu x)\le\mathbf{1}_S(x)$ for $x>x_0$, we have
\[
\begin{aligned}
\liminf_{T\to\infty}\frac{\mathcal L^1(S\cap[x_0,x_0+T])}{T}
&\ge\lim_{T\to\infty}\frac1T\int_{x_0}^{x_0+T}\varphi(\omega x,\nu x)\,dx\\
&=\int_{\T^{m+n}}\varphi(a,b)\,da\,db>0.
\end{aligned}
\]
Consequently, $\mathcal L^1(S)=+\infty$. For a.e. $x\in S$,
\[
\tfrac12|u'(x)|^2=c-F(\omega x)-G(\nu x)u(x)\ge\varepsilon,
\]
which contradicts $u'\in L^1(x_0,+\infty)$.

It remains to consider $F\equiv c$, in which case
\[
\tfrac12|u'(x)|^2=-G(\nu x)u(x)\quad\text{a.e. in }\R.
\]
Since $G\ge0$ and $G\not\equiv0$, there exists $\eta>0$ such that $\{x>x_0:G(\nu x)>\eta\}$ has positive lower asymptotic density, by the same argument as above. If $u_\infty<0$, then $u(x)\le u_\infty/2$ for all sufficiently large $x$, and hence $|u'(x)|^2\ge-u_\infty G(\nu x)$ a.e. there, contrary to $u'\in L^1(x_0,+\infty)$. If $u_\infty>0$, then $G(\nu x)u(x)>0$ at arbitrarily large $x$, contrary to $G(\nu x)u(x)\le0$.

Finally, if $u_\infty=0$, then $u\ge0$ on $[x_0,+\infty)$ by monotonicity. The equation implies $u'=0$ a.e. on this half-line, so $u\equiv0$ there. Take $t_0<0$ such that $\gamma(t)\ge x_0$ for $t\le t_0$. By~\eqref{eq:cal-energy}, for any $a<b\le t_0$,
\[
\int_a^b|\dot\gamma(s)|^2\,ds=u(\gamma(b))-u(\gamma(a))=0.
\]
Thus $\gamma$ is constant on $(-\infty,t_0]$, contrary to $\gamma(s)\to+\infty$ as $s\to-\infty$.

Therefore $\gamma$ is bounded and, by monotonicity, has a finite limit $x_\gamma$. By~\eqref{eq:calibration} and the boundedness of $u$,
\[
\int_{-\infty}^0(L_u+c)(\gamma(s),\dot\gamma(s))\,ds\le\operatorname{osc}_{\R}u.
\]
Since $c-F(\omega x)-G(\nu x)u(x)\ge0$ and $\gamma(s)\to x_\gamma$, continuity gives $F(\omega x_\gamma)+G(\nu x_\gamma)u(x_\gamma)=c$. Moreover, by~\eqref{eq:cal-energy},
\[
\frac1T\int_{-T}^0|\dot\gamma(s)|^2\,ds\to0.
\]
Together with $\gamma(s)\to x_\gamma$ and the uniform velocity bound, this implies the weak convergence in~\eqref{eq:cal-endpoint}. Finally,~\eqref{eq:no-escape-cal} follows from the boundedness of $\gamma$.
\end{proof}

\begin{defn}\label{defn:closed}
A Borel probability measure $\mu\in\mathfrak P(\R^2)$ is called {\bf closed} if
\[
\int_{\R^2}|q|\,d\mu<\infty,\qquad
\int_{\R^2}q\varphi'(x)\,d\mu(x,q)=0\quad\text{for all }\varphi\in C_c^1(\R).
\]
Write $\mathfrak C$ for the family of closed measures.
\end{defn}

\begin{lem}\label{lem:close-mea}
Let $c\ge\max_{\T^m}F$, let $u\in\mathrm{BUC}(\R)$ solve~\eqref{eq:hj}, and let $\gamma$ be a backward calibrated curve for $u$. The family
\[
\mu_T:=\frac1T\int_{-T}^0\delta_{(\gamma(s),\dot\gamma(s))}\,ds
\]
is tight, and every weak limit $\mu$ as $T\to+\infty$ belongs to $\mathfrak C$ and satisfies $\int_{\R^2}(L_u+c)\,d\mu=0$.
\end{lem}
\begin{proof}
By Lemmas~\ref{lem:cal-regularity} and~\ref{lem:lose-no}, the measures $\mu_T$ are supported on a common compact subset of $\R^2$. For any $\varphi\in C_c^1(\R)$,
\begin{equation}\label{eq:asymp-closed}
\int_{\R^2}q\varphi'(x)\,d\mu_T(x,q)
=\frac{\varphi(\gamma(0))-\varphi(\gamma(-T))}{T}\to0.
\end{equation}
Passing to the limit gives $\mu\in\mathfrak C$. Similarly, by~\eqref{eq:calibration},
\[
\int_{\R^2}(L_u+c)\,d\mu_T
=\frac{u(\gamma(0))-u(\gamma(-T))}{T}\to0,
\]
and hence $\int_{\R^2}(L_u+c)\,d\mu=0$.
\end{proof}

By~\eqref{eq:sq-action} and Lemma~\ref{lem:close-mea}, the minimum of $\int_{\R^2}(L_u+c)\,d\mu$ over $\mathfrak C$ is zero. We define the following two families of measures.

\begin{defn}\label{defn:mather}
The {\bf (physical) Mather measures} associated with a BUC solution $u$ of~\eqref{eq:hj} at level $c\ge\max_{\T^m}F$ are gathered into
\begin{equation}\label{eq:mather-action}
\mathfrak M(u):=\left\{\mu\in\mathfrak C:\int_{\R^2}(L_u+c)\,d\mu=0\right\}.
\end{equation}
Its {\bf ordinal} subclass is defined by
\[
\mathfrak M_-(u):=\left\{\mu\in\mathfrak M(u):\int_{\R^2}G(\nu x)\,d\mu=0\right\}.
\]
\end{defn}


\begin{lem}\label{lem:mat-mea}
Let $c\ge\max_{\T^m}F$ and let
$u\in\mathrm{BUC}(\R)$ solve~\eqref{eq:hj}.
Then $\mathfrak M(u)\ne\varnothing$. More precisely, setting
\[
E_u:=\{x\in\R:F(\omega x)+G(\nu x)u(x)=c\},
\quad
E_c^-:=\{x\in\R:F(\omega x)=c,\ G(\nu x)=0\},
\]
we have
\begin{equation}\label{eq:mather-support}
\begin{aligned}
\mathfrak M(u)
&=\overline{\operatorname{co}}
\{\delta_{(x,0)}:x\in E_u\},\\
\mathfrak M_-(u)
&=\overline{\operatorname{co}}
\{\delta_{(x,0)}:x\in E_c^-\},
\end{aligned}
\end{equation}
where $\overline{\operatorname{co}}$ denotes the closed
convex hull with respect to the weak topology of
probability measures.
Every backward calibrated occupation limit is a Dirac
measure in $\mathfrak M(u)$.
\end{lem}

\begin{proof}
By~\eqref{eq:sq-action}, a probability measure has zero
action if and only if it is supported on $E_u\times\{0\}$,
and every such measure is closed.
Since $E_u$ is closed, the first equality
in~\eqref{eq:mather-support} follows.
As $G\ge0$, the additional condition
\[
\int_{\R^2}G(\nu x)\,d\mu=0
\]
restricts the support to $E_c^-\times\{0\}$,
giving the second equality.
Finally, Lemma~\ref{lem:lose-no} yields
$\delta_{(x_\gamma,0)}\in\mathfrak M(u)$
for every backward calibrated curve $\gamma$.
\end{proof}

\begin{rmk}\label{rmk:ordinal-intrinsic}
Aforementioned result reveals an important feature:
Although the physical Mather measures $\mathfrak M(u)$ is related  with a particular solution $u$, its ordinal part is not.  Next, we will see how to use such an intrinsic set to 
get a comparison principle for any two solutions.
\end{rmk}

\begin{prop}\label{prop:comparison-mather}
Suppose $c\ge\max_{\T^m}F$ and $u,v\in\mathrm{BUC}(\R)$ are viscosity
solutions of~\eqref{eq:hj}. If
\begin{equation}\label{eq:compact-mea}
\int_{\R^2}(u(x)-v(x))d\mu(x,q)\le0
\quad\text{for every }\mu\in\mathfrak M_-(u),
\end{equation}
then $u\le v$ on $\R$. Equivalently, by~\eqref{eq:mather-support}, it
is enough to assume
\begin{equation}\label{eq:contact-comparison}
u(x)\le v(x)\quad\text{for every }x\in E_c^-.
\end{equation}
In particular, for every $c>\max_{\T^m}F$, equation~\eqref{eq:hj}
has at most one {\rm BUC} viscosity solution. The same uniqueness holds at
$c=\max_{\T^m}F$ whenever $E_c^-=\varnothing$.
\end{prop}
\begin{proof}
Set $w=u-v$ and $\alpha:=\sup_{\R}w$. Assume $\alpha>0$.
Choose any $x_0\in\R$ with
\[
w(x_0)=\alpha-\varepsilon>0,\qquad 0\le\varepsilon<\alpha/2;
\]
we may take $\varepsilon=0$ if the supremum is attained, and otherwise
choose an approximate maximizer. Let $\gamma$ be a backward calibrated
curve for $v$ ending at $x_0$. We claim that
\begin{equation}\label{eq:w-propagation}
w(\gamma(t))\ge w(x_0)>0\quad(t\le0),\qquad
\int_{-\infty}^0G(\nu\gamma(s))w(\gamma(s))ds\le\varepsilon.
\end{equation}
To prove this, work first on a time interval $[t,0]$ on which
$w(\gamma(s))\ge0$. The dynamic-programming inequality for the
subsolution $u$ and the calibration equality for $v$ imply
\[
\begin{aligned}
u(x_0)-u(\gamma(t))
&\le\int_t^0[L_u(\gamma,\dot\gamma)+c]ds\\
&=\int_t^0[L_v(\gamma,\dot\gamma)+c]ds
 -\int_t^0 G(\nu\gamma(s))w(\gamma(s))ds\\
&=v(x_0)-v(\gamma(t))
 -\int_t^0 G(\nu\gamma(s))w(\gamma(s))ds.
\end{aligned}
\]
Hence
\begin{equation}\label{eq:w-defect}
w(\gamma(t))\ge w(x_0)
+\int_t^0G(\nu\gamma(s))w(\gamma(s))ds.
\end{equation}
By continuity, the strict positivity at time $0$ propagates backward
to every $t<0$, so~\eqref{eq:w-defect} holds on the whole backward ray.
Since $w\le\alpha$, the integral is at most
$\alpha-w(x_0)=\varepsilon$, establishing~\eqref{eq:w-propagation}.

By Lemma~\ref{lem:lose-no} applied to the calibrated curve for $v$,
$\gamma(s)\to x_\gamma\in\R$ as $s\to-\infty$. Hence
$w(x_\gamma)\ge w(x_0)>0$. If $G(\nu x_\gamma)>0$, continuity would
make the nonnegative integrand in~\eqref{eq:w-propagation} bounded
below by a positive constant for all sufficiently negative times,
contrary to its finite integral. Therefore
\[
G(\nu x_\gamma)=0.
\]
The endpoint relation $F(\omega x_\gm)+G(\nu x_\gm)v(x) = c$ from
\eqref{eq:cal-endpoint} gives $F(\omega x_\gamma)=c$; hence
$x_\gamma\in E_c^-$. This contradicts~\eqref{eq:contact-comparison}.
Thus $\alpha\le0$ and $u\le v$.

Finally, if $c>\max_{\T^m}F$, the set $E_c^-$ is empty, so the comparison
hypothesis is vacuous. Apply the result to both ordered pairs to
obtain uniqueness. The same argument applies at the boundary when
$E_c^-=\varnothing$.
\end{proof}

\section{A quantitative vanishing-discount limit for quasi-periodic setting}\label{s3}
In this section, we derive a quantitative estimate for $\lambda u_\lambda$ toward the ergodic constant as $\lambda\to 0_+$, where $u_\lambda$ solves a discounted quasi-periodic Hamilton--Jacobi equation. Let $\lambda>0$, $V\in C(\T^n)$ and $\nu\in\R^n$ is a nonresonant frequency. 
For any $\lambda>0$,  there exists a unique viscosity solution $u_\lambda\in {\rm BUC}(\R)$ solving (see \cite{Ishii_almost_periodic_1999}).
 \begin{equation}\label{eq:hj2}
     \lambda u_\lambda(x) + \frac{1}{2}|u'_\lambda(x)|^2 + V(\nu x) = 0, \qquad x\in\R.
 \end{equation}
It is clear that $0$ is always a subsolution of \eqref{eq:hj2} and the comparison principle guarantees that $u_\lambda \geq 0$. It was pointed out in the framework of almost-periodic homogenization \cite{Ishii_almost_periodic_1999} that, there exists $\overline{H}(0)\in \R$ such that 
\begin{equation*}
    \lim_{\lambda \to 0} \lambda u_\lambda(x)  = -\overline{H}(0) \qquad\text{locally uniformly}.
\end{equation*}
In the periodic setting, $\{u_\lb\}_{\lb>0}$ is uniformly bounded, and thus $|\lambda u_\lambda + \overline{H}(0)| \leq C\lambda$, see \cite{tran_hamilton-jacobi_2021}. By contrast, in the quasi-periodic setting, $\{u_\lb\}_{\lb>0}$ are not uniformly bounded (see the proof of Theorem \ref{thm:2} below), hence such a rate is not clear. 
Nonetheless, we quantify the convergence rate of $\lambda u_\lambda$ as $\lambda\rightarrow 0^+$, and prove its optimality by constructing a potential such that the matching bound is attained, for almost every frequency. 
%
%
%

\begin{lem} The family
$\{u_\lambda\}_{\lambda\in(0,1]}$ are uniformly Lipschitz and uniformly semi-concave.
\end{lem}
\begin{proof}
    The proof follows from standard optimal control method \cite{cannarsa_semiconcave_2004,han_remarks_2022}, or by a vanishing viscosity argument \cite{Lions1982GeneralizedEquations, bardi_optimal_1997}. 
\end{proof}
%

%

\begin{proof}[Proof of Theorem \ref{thm:2}] Without loss of generality, we can assume $\max_{\T^n} V = 0$, and an easy deduction is that $\overline{H}(0) = 0$, see \cite{hu_polynomial_2025}. \smallskip

{\it \underline{(i) The upper bound for all potetials.}} By Proposition~\ref{prop:l-eps-nD}, the set of frequency $\nu\in \R^n$ such that with $f(x) = V(\nu x)$ for $x\in \R$ then the inclusion interval $\ell_\varepsilon = \ell_\varepsilon(f)$ satisfies 
\begin{equation}\label{eq:leps}
    \ell_\varepsilon(f) \leq C \varepsilon^{-\frac{n-1}{\alpha}}  |\log(\varepsilon)|^{3(n-1)}
\end{equation}
has full measure in $\R$, where $C = C(V,\nu)$. Take such a frequency $\nu$, we establish \eqref{eq:vanishing-rate}. 
For $\lambda>0$ and $x\in \R$, $u_\lambda(x)$ admits the optimal control representation (see \cite{tran_hamilton-jacobi_2021, bardi_optimal_1997}):
\begin{equation}\label{eq:dpp}
    u_\lambda(x)=\inf_{\substack{\gamma\in \mathrm{AC}((-\infty,0];\R)\\
    \gamma(0)=x}}
    \int_{-\infty}^{0} e^{\lambda t}
    \left(\frac{|\dot\gamma(t)|^2}{2}-V(\nu \gamma(t))\right)\,dt.
\end{equation}
Since $V\leq 0$, the function $u\equiv 0$ is a subsolution of \eqref{eq:hj2}, whence $u_\lambda\ge0$; taking the constant path $\gamma\equiv x$ in \eqref{eq:dpp} gives
\begin{equation*}
    0\leq \lambda u_\lambda(x)\leq -V(\nu x)\le \|V\|_\infty,\qquad \text{for all}\; x\in\R.    
\end{equation*}
Thus $\{\lambda u_\lambda\}$ is uniformly bounded. 
Fix $\varepsilon\in(0,\frac{1}{2})$ to be chosen later (depends on $\lambda$). Let $\ell_\varepsilon$ be the inclusion length of $x\mapsto V(\nu x)$. Any interval of length $\ell_\varepsilon$ contains $\tau\in \R$ such that 
\begin{equation*}
    |V(\nu (x+\tau))-V(\nu x)|<\varepsilon,\qquad \text{for all}\; x\in\R.    
\end{equation*}
Since $\max_{\T^n} V = 0$ and $\{\nu x:x\in\R\}$ is dense in $\T^n$, there exists $\tilde{x}\in\R$ be such that $-\varepsilon < V(\nu \tilde{x}) \leq 0$.
For every $\varepsilon$-period $\tau$, we deduce that 
\begin{equation*}
    V(\nu(\tilde{x}+\tau)) \geq V(\nu \tilde{x})  - \varepsilon > -2\varepsilon.
\end{equation*}
In other words, the set $E_{2\varepsilon} = \{z\in \R: -V(\nu z) \leq 2\varepsilon\}$
is relatively dense in $\R$, as every interval of length $\ell_\varepsilon$ contains an element of $E_{2\varepsilon}$. 
We construct an admissible curve $\gamma$ to obtain the upper bound for $\lambda u_\lambda$ as follows.
Fix $x\in\R$ and choose $z\in E_{2\varepsilon}$ with $|z-x|\leq \ell_\varepsilon$. 
Define $\gamma\in {\rm AC}((-\infty,0];\R)$ by 
\begin{equation*}
    \gamma(t) = 
    \begin{cases}
    \begin{aligned}
        &z &&\quad  t\in(-\infty, -\tau_0] \\
        &\frac{t}{\tau_0}(x-z) + x &&\quad  t\in [-\tau_0, 0].
    \end{aligned}    
    \end{cases}, 
    \quad \text{where}\quad  
    v:=(2\|V\|_\infty)^{1/2} \;\text{and}\; \tau_0 = \frac{\ell_\varepsilon}{v}. 
\end{equation*}
Since $0\leq -V(\nu z)\leq \varepsilon$ and $-V\le\|V\|_\infty$, from \eqref{eq:dpp} we have
\begin{align*}
    u_\lambda(x) 
    &\leq 
    \int_{-\infty}^0 e^{\lambda t} \left(\frac{1}{2}|\dot{\gamma}(t)|^2 - V(\nu\gamma(t))\right) \;dt \\
    &= -V(\nu z) \int_{-\infty}^{-\tau_0} e^{\lambda t}\;dt + \int_{-\tau_0}^0 e^{\lambda t}\left(  \left|\frac{x-z}{\tau_0}\right|^2 - V\left(\nu \gamma(t)\right) \right)\;dt.
\end{align*}
Since $|x-z|\leq \ell_\varepsilon$ and $\frac{\ell_\varepsilon}{\tau_0} = v$, we deduce that 
\begin{align}
    \lambda u_\lambda(x)  
    &\leq 
    2\varepsilon  e^{-\lambda \tau_0} + \left(\frac{1}{2}|v|^2 + \Vert V\Vert_\infty \right) (1-e^{-\lambda \tau_0}) \nonumber \\
    &= 2\varepsilon  e^{-\lambda \tau_0} + 2\Vert V\Vert_\infty(1-e^{-\lambda \tau_0})
    \leq 2\varepsilon + 2\Vert V\Vert_\infty \lambda \tau_0  
    \leq 2\left(\varepsilon + (2\Vert V\Vert_\infty)^{1/2} \lambda \ell_\varepsilon\right).  \label{eq:key00}
\end{align}
Thanks to \eqref{eq:leps}, we have 
\begin{equation*}
    \lambda u_\lambda(x)\leq 
        2\left( \varepsilon + C\lambda \varepsilon^{-\frac{n-1}{\alpha}} |\log(\varepsilon)| ^{3(n-1)}  \right).
\end{equation*}
Finally, we choose
\begin{align*}
    \varepsilon = \lambda^\frac{\alpha}{\alpha+n-1} |\log \lambda|^{\frac{3\alpha(n-1)}{\alpha+n-1}} 
\end{align*}
to deduce the conclusion \eqref{eq:vanishing-rate} where $C$ depends on $V$ and $\nu$. \smallskip

{\it \underline{(ii). Upper bound for general Diophantine index $\sigma\geq n-1$.}} In \eqref{eq:key00}, we use $\ell_\varepsilon(f) \leq C\varepsilon^{-\sigma/\alpha}$ from Proposition \ref{prop:l-eps-nD} to deduce that
\begin{equation*}
    \lambda u_\lambda(x) \leq 2\varepsilon +(2\Vert V\Vert_\infty)^{1/2} \ell_\varepsilon \leq 2\varepsilon +C \lambda \varepsilon^{-\sigma/\alpha} \leq C\lambda^\frac{\alpha}{\alpha+\sigma}
\end{equation*}
by choosing $\varepsilon = \lambda^\frac{\alpha}{\alpha+\sigma}$.

{\it \underline{(iii). Matching lower bound for a specific potential.}}
Fix $n\geq 2$, $\alpha\in (0,1]$, and $0<\kappa \leq 4^{-\alpha}$. We define
\begin{equation}\label{eq:fkappa}
    f(x) = \min\{d_{\T^n}(x)^\alpha, \kappa\}  \in C^{0,\alpha}(\T^n). 
\end{equation}
Let $\nu = (\omega,1)=(\omega_1,\ldots, \omega_{n-1}, 1)$ be a frequency such that \eqref{eq:leps} holds. We note that $\{k\omega\}_{k\in \Z}$ is uniformly distributed modulo $1$ in $\R^{n-1}$ (see \cite[Example 6.1]{kuipers_uniform_1974}). 
Regarding \eqref{eq:hj2}, we define $V = -f$ and
\begin{equation*}
    M_\lambda = \max_{x\in \R} |\lambda u_\lambda(x)| =  \max_{x\in \R} \lambda u_\lambda(x)
\end{equation*}
since $u_\lambda \geq 0$. By \eqref{eq:vanishing-rate}, there exists $C = C(f, \nu)$ such that
\begin{equation*}
    M_\lambda  \leq C \lambda^{\frac{\alpha}{\alpha+n-1}} |\log \lambda|^{\frac{3\alpha(n-1)}{\alpha+n-1}}. 
\end{equation*}
We consider $\lambda$ small such that
\begin{equation}\label{eq:condkappa}
    r = M_\lambda^{1/\alpha} < \frac{1}{2(1+|\omega|)} \qquad\text{and}\qquad M_\lambda <  \frac{\kappa}{2}. 
\end{equation}
We observe that, if $x\in \R$, then
\begin{equation*}
    (\omega x,x) \in \overline{B}_r(0) 
    \qquad\Longleftrightarrow \qquad 
    \Vert\omega x - m\Vert_2^2 + |x-m'|^2 \leq r^2 \quad \text{for some}\;(m,m')\in \Z^{n-1}\times \Z. 
\end{equation*}
This implies that, if $x=k+s = [x] + \{x\}$, where $k\in \Z$ is the integer part (the nearest integer of $x$) and $s\in [0,1)$ then $0\leq s<r$, and
\begin{equation*}
    \Vert k\omega - m\Vert_\infty \leq \Vert k\omega - x\omega\Vert_\infty + \Vert x\omega - m\Vert_\infty \leq |s||\omega| + \Vert x\omega - m \Vert_2 < r(1+|\omega|).
\end{equation*}
Let us define
\begin{align*}
    \mathcal{R}_r = \big\{x\in \R: d_{\T^n}((\omega x, x),0) \leq r\big\}, 
    \qquad 
    \mathcal{K}_r = \big\{k\in\Z: \mathrm{dist}_\infty(k\omega, \Z^{n-1})\leq r(1+|\omega|)\big\}.
\end{align*}
The argument above implies that if $x\in \mathcal{R}_r$ then $k=[x] \in \mathcal{K}_r$, and 
\begin{align*}
    \mathcal{R}_r \subset \bigcup_{k\in \mathcal{K}_r} [k-r,k+r].
\end{align*}
Since $\{k\omega\}_{k\in \Z}$ is equi-distributed modulo $1$ over $\Z^{n-1}$ (by \cite[Example 6.1]{kuipers_uniform_1974}), we have
\begin{equation*}
    \lim_{N\to \infty} \frac{\#(\mathcal{K}_r\cap \{1,\ldots, N\})}{N}
    = (2R)^{n-1}, \qquad \text{where}\qquad R = r(1+|\omega|). 
\end{equation*}
Choose 
\begin{equation}\label{eq:Lr}
    N = m L_r, \qquad\text{where}\qquad
    L_r = \left\lfloor \frac{1}{2(2R)^{n-1}}\right\rfloor. 
\end{equation}
For $m$ large enough, we have 
\begin{equation*}
    \#(\mathcal K_r\cap\{1,\ldots,N\}) < \frac{3}{2}(2R)^{n-1}N 
    = \frac{3}{2}(2R)^{n-1}  m \left\lfloor \frac{1}{2(2R)^{n-1}}\right\rfloor 
    < m.
\end{equation*}
Partition \(\{1,\ldots,N\}\) into \(m\) disjoint blocks, each consisting of $L_r$ consecutive integers. Then there exists one block $ \{q,\ldots,q+L_r-1\}$ that contains no element of $\mathcal{K}_r$.
Let 
\begin{equation*}
    I_r = \left( q-\frac{1}{2}, q+L_r - \frac{1}{2} \right).
\end{equation*}
We claim that 
\begin{equation}\label{eq:Mm}
    f(\omega x,x) > M_\lambda \quad\text{for all}\;x\in I_r \qquad\text{and}\qquad 
    f(\omega x,x) =\kappa \quad\text{for all}\;x\in \bigcup_{k\in I_r} \left[k+\tfrac{1}{4}, k+\tfrac{3}{4}\right]. 
\end{equation}
Indeed, for $x\in I_r$ then we must have $d_{\T^n}((\omega x,x),0) > r$, since otherwise, it forces $k = [x] \in \mathcal{K}_r$, which is a contradiction. Therefore $d_{\T^n}((\omega x,x),0) > r = M_\lambda^{1/\alpha} $ and hence
\begin{equation*}
    f(\omega x,x) = \min\big\{d_{\T^2}(\omega x, x)^\alpha, \kappa \big\} > M_\lambda
\end{equation*}
thanks to \eqref{eq:condkappa}. 
On the other hand, for every integer \(k\in I_r\) and
\(x\in[k+\tfrac14,k+\tfrac34]\), we have 
\begin{align*}
    d_{\T^n}((\omega x,x),0) \geq \tfrac{1}{4} \qquad\Longrightarrow\qquad f(\omega x,x) = \min\big \{ d_{\T^n}((\omega x,x),0), \kappa \big\} = \kappa
\end{align*}
thanks to $\frac{1}{4^\alpha}\geq \kappa$. 
Consequently, for \(L_r\geq 4\), we have
\begin{equation*}
    |E_r| \geq \frac{L_r-2}{2} \geq \frac{L_4}{4} 
    \qquad\text{where}\qquad 
    E_r = 
    \{x\in I_r:f(\omega x,x)=\kappa\}.
\end{equation*}
For simplicity, let $m_\lambda(x) = \lambda u_\lambda(x)$ for $x\in \R$. 
Using the PDE of $u_\lambda$, we have
\begin{equation*}
    |m_\lambda'(x)| = \lambda\sqrt{2(f(\omega x,x) - m_\lambda(x))} \qquad\text{for a.e.}\; x\in \R. 
\end{equation*}
Recall that $m_\lambda(x) \leq M_\lambda < \frac{\kappa}{2}$ for all $x\in \R$, hence
\begin{equation*}
    \lambda\sqrt{2(f(\omega x,x) - m_\lambda(x))} \geq \lambda\sqrt{2\left(\kappa - \tfrac{1}{2}\kappa \right) } = \lambda\sqrt{\kappa} \qquad\text{for all}\; x\in E_r.
\end{equation*}
As a consequence, we have
\begin{equation}\label{eq:clue1}
    \int_{I_r} |m'_\lambda(x)|\;dx \geq \int_{E_r} |m'_\lambda(x)|\;dx \geq \frac{L_r}{4}(\lambda\sqrt{\kappa}).
\end{equation}
We claim that on \(I_r\), \(m_\lambda\) first increases, attains a maximum, and then decreases. Indeed, $m_\lambda$ is continuous, and if it attains a minimum at $x_0\in I_r$,  then by the supersolution test we have
\begin{equation*}
    \lambda u_\lambda(x_0) - f(\omega x_0,x_0) \geq 0 \qquad\Longrightarrow\qquad m_\lambda(x_0) \geq f(\omega x_0,x_0) \geq M_\lambda
\end{equation*}
which is a contradiction to \eqref{eq:Mm}. As a consequence, $m_\lambda$ attains a maximum at $x_r\in I_r$. Writing $I_r = (a_r,b_r)$, we have
\begin{equation}\label{eq:clue2}
    \int_{I_r}|m'_\lambda(x)|\;dx = \int_{a_r}^{x_r} m'_\lambda(x)\;dx  -\int_{x_r}^{b_r} m'_\lambda(x)\;dx = -m_\lambda(a_r) - m_\lambda(b_r) \leq 2M_\lambda. 
\end{equation}
From \eqref{eq:clue1}, \eqref{eq:clue2}, and \eqref{eq:Lr} we deduce that 
\begin{equation*}
    2M_\lambda \geq \frac{\lambda \sqrt{\kappa}}{4}L_r \geq \frac{\lambda\sqrt{\kappa}}{4} \frac{1}{4(2R)^{n-1}} = \left(\frac{\sqrt{\kappa}}{2^{n+3} (1+|\omega|_2)^{n-1} }\right) \frac{\lambda}{r^{n-1}}.
\end{equation*}
Thanks to \eqref{eq:condkappa} we have
\begin{equation*}
    M_\lambda = r^\alpha \geq C\lambda^{\frac{\alpha}{\alpha+n-1}}
\end{equation*}
for a constant $C = C(\omega, \alpha, n)$. 
\end{proof}

\medskip

\noindent{\it Proof of Corollary \ref{cor:buc-existence}:}
Set
\[
c_*:=\max_{\T^m}F,\qquad
E:=\{x\in\R:f(x)=c_*\}.
\]
Then the equation
\begin{equation}\label{eq:undiscounted}
    \frac12|u'(x)|^2+f(x)=c_*,\qquad x\in\R,
\end{equation}
admits a viscosity solution due to \cite{fathi_weak_2007}. In fact, $c_*$ is the minimal value such that aforementioned \eqref{eq:undiscounted} is solvable.  For each $\lambda>0$, let $u_\lambda\in\mathrm{BUC}(\R)$
be the unique viscosity solution of
\begin{equation}\label{eq:discount-buc}
    \lambda u_\lambda+\frac12|u_\lambda'|^2+f(x)=c_*.
\end{equation}
Due to the optimal control representation, 
\begin{equation}\label{eq:discount-buc-rep}
    u_\lambda(x)=
    \inf_{\substack{\gamma\in AC((-\infty,0];\R)\\
                    \gamma(0)=x}}
    \int_{-\infty}^0 e^{\lambda s}
    \left(\frac12|\dot\gamma(s)|^2
    +c_*-f(\gamma(s))\right)ds.
\end{equation}
In particular, $u_\lambda\ge0$ and
$\{u_\lambda\}_{\lambda>0}$ is uniformly Lipschitz
by coercivity.

Suppose first that $E$ is relatively dense.
There exists $R>0$ such that for every $x\in\R$
we can find $y\in E$ with $|x-y|\le R$.
Taking the admissible curve
\[
    \gamma(s)=
    \begin{cases}
        y, & s\le-1,\\
        y+(s+1)(x-y), & -1\le s\le0,
    \end{cases}
\]
in~\eqref{eq:discount-buc-rep}, we obtain
\[
    0\le u_\lambda(x)
    \le \frac12 R^2+c_*-\inf_{\R}f.
\]
Hence $\{u_\lambda\}_{\lambda>0}$ is uniformly
bounded and uniformly Lipschitz.
Up to a subsequence, $u_\lambda$ converges locally
uniformly to some $u\in\mathrm{BUC}(\R)$ as
$\lambda\to0^+$.
By the stability of viscosity solutions, $u$
solves~\eqref{eq:undiscounted}.

\smallskip
\noindent
Conversely, suppose that~\eqref{eq:undiscounted}
admits a viscosity solution $u\in\mathrm{BUC}(\R)$.
Since $u-\inf_{\R}u$ is a supersolution
of~\eqref{eq:discount-buc}, the comparison
principle yields
\[
    0\le u_\lambda\le u-\inf_{\R}u
    \le\operatorname{osc}_{\R}u.
\]
Set $C:=1+\operatorname{osc}_{\R}u$.
For each $x\in\R$ and $\lambda>0$, we can choose
an admissible curve $\gamma_\lambda$ ending at $x$
such that
\[
    \int_{-\infty}^0 e^{\lambda s}
    \left(\frac12|\dot\gamma_\lambda(s)|^2
    +c_*-f(\gamma_\lambda(s))\right)ds
    \le C.
\]
Since $e^{\lambda s}\ge e^{-1}$ on
$[-1/\lambda,0]$, we have
\begin{equation}\label{eq:discount-action-bound}
    \int_{-1/\lambda}^0
    \left(\frac12|\dot\gamma_\lambda(s)|^2
    +c_*-f(\gamma_\lambda(s))\right)ds
    \le eC.
\end{equation}
Consequently, there exists
$s_\lambda\in[-1/\lambda,0]$ such that,
with $y_\lambda:=\gamma_\lambda(s_\lambda)$,
\begin{equation}\label{eq:near-contact}
    c_*-f(y_\lambda)\le eC\lambda.
\end{equation}
Moreover, by~\eqref{eq:discount-action-bound}
and Young's inequality,
\begin{align*}
    eC
    &\ge
    \int_{s_\lambda}^0
    |\dot\gamma_\lambda(s)|
    \sqrt{2(c_*-f(\gamma_\lambda(s)))}\,ds\\
    &\ge
    \left|\int_{y_\lambda}^{x}
    \sqrt{2(c_*-f(z))}\,dz\right|.
\end{align*}

If $F$ is constant, then $E=\R$ and there is
nothing to prove. Otherwise, by the nonresonance
of $\omega$,
\[
    \frac1T\int_a^{a+T}\sqrt{2(c_*-f(z))}\,dz
    \longrightarrow
    \int_{\T^m}\sqrt{2(c_*-F(\theta))}\,d\theta>0
\]
as $T\to+\infty$, uniformly in $a\in\R$.
Thus there exist $T_0,K>0$ such that
\[
    \left|\int_y^x\sqrt{2(c_*-f(z))}\,dz\right|
    \ge K|x-y|
    \qquad\text{whenever }|x-y|\ge T_0.
\]
It follows that
\[
    |x-y_\lambda|
    \le\max\{T_0,eC/K\}=:R,
\]
where $R$ is independent of $x$ and $\lambda$.

For each fixed $x\in\R$, up to a subsequence,
$y_\lambda\to y\in[x-R,x+R]$ as $\lambda\to0^+$.
By~\eqref{eq:near-contact} and the continuity of $f$,
we have $f(y)=c_*$, hence $y\in E$.
Therefore,
\[
    E\cap[x-R,x+R]\ne\varnothing
    \qquad\text{for every }x\in\R,
\]
which proves the relative density of $E$.\qed

\section{An inverse problem for effective Hamiltonians in quasi-periodic media}\label{s4}

In this section we study the relation between a potential $f\in \mathrm{AP}(\R)$ and its corresponding effective Hamiltonian for a classical mechanics Hamiltonian. A generalization for the separable settings of a non-quadratic Hamiltonian is also considered. 
The main tool we use in this section is the probability distribution measure $\mu_f$ from Lemma \ref{lem:basicAPR}.

\subsection{Classical mechanics Hamiltonian}

The effective Hamiltonian has some representations formula extending the periodic case, which we refer to \cite[Chapter 5]{tran_hamilton-jacobi_2021} for details. 
We recall the following basic properties of the effective Hamiltonian associated to the classical mechanics Hamiltonian (see \cite{hu_polynomial_2025, mather_action_1991}). 

For convenience in the sign convention used in the following representation \eqref{eq:presentationQuad}, we work with $H(x,p) = \frac{1}{2}|p|^2 - f(x)$ instead of the original $H(x,p) = \frac{1}{2}|p|^2 + f(x)$.

\begin{lem} Assume $H(x,p) = \frac{1}{2}|p|^2 - f(x)$ where $f\in \mathrm{AP}(\R)$. 
\begin{enumerate}[(i)]
    \item Let $a = \inf f$. Then $\overline{H}(p) \geq -a$ for $p\in \mathbb{R}$, $\overline{H}(0) = -a$, and $\overline{H}$ is convex and even. We have 
    \begin{equation}\label{eq:presentationQuad}
    \begin{cases}
    \begin{aligned}
        \mathcal{M}\left(\sqrt{2(\overline{H}(p) + f)}\right)
            &= p  
            &&\quad\text{if}\quad p \geq p_0, \\
        \overline{H}(p) &= -a
            &&\quad\text{if}\quad p\in \left[-p_0,p_0\right],
    \end{aligned}
    \end{cases}, \qquad p_0 = \mathcal{M}(-a+f). 
    \end{equation}
    \item If $p\notin \left[p_0^-,p_0^+\right]$, then $\overline{H}(p) > -a$, and there exists a unique (up to adding a constant) exact $C^1(\mathbb{R})$ sublinear corrector to the cell problem \eqref{eq:CPdelta}.
    
    \item 
    We have
    \begin{align}\label{eq:12expansion}
        \overline{H}(kp) = \frac{1}{2}|kp|^2 - \mathcal{M}(f) + \mathcal{O}\left(\frac{1}{k^2}\right) \qquad\text{as}\;k\to\infty.
    \end{align}
    
\end{enumerate}
\end{lem}
\begin{proof} We refer to \cite[Lemma 3.1]{hu_polynomial_2025} or Theorem \ref{thm:generalInverse} below for the proofs of (i) and (ii). For (iii), by the representation formula (see also \cite[Lemma 3.2]{hu_polynomial_2025}), for $k\gg 1$ and $p>0$ we have
    \begin{align*}
        kp = \mathcal{M}\left( \big( 2(\overline{H}(kp) + f(x))\big)^{1/2} \right). 
    \end{align*}
    We obtain $\left|\overline{H}(kp) - \frac{1}{2}k^2p^2\right| \leq \Vert f\Vert_{L^\infty(\R)}$, and thus $\lim_{k\to \infty} \frac{kp}{\overline{H}(kp)^{1/2}} = 1$. By Taylor's expansion 
    \begin{align*}
        \sqrt{\overline{H}(kp) + f(x)} 
        &= \sqrt{\overline{H}(kp)}  + \frac{1}{2} \frac{f(x)}{\overline{H}(kp)^{1/2}} - \frac{1}{8}\frac{f(x)^2}{\overline{H}(kp)^{3/2}} + \mathcal{O}\left(\frac{f(x)^3}{\overline{H}(kp)^{5/2}}\right) 
    \end{align*}
    as $k\to \infty$. Therefore
    \begin{align*}
        \frac{kp}{\sqrt{2}} = \overline{H}(kp)^{1/2} + \frac{\mathcal{M}(f)}{2  \overline{H}(kp)^{1/2} } - \frac{\mathcal{M}(f^2)}{8  \overline{H}(kp)^{3/2} } + \mathcal{O}\left(\frac{1}{k^5}\right), \qquad k\to \infty.
    \end{align*}
    This implies \eqref{eq:12expansion}.
\end{proof}

We next investigate to what extent the potential can be recovered from $\overline H$. This inverse problem was studied in \cite{luo_inverse_2016, tran_rigidity_2018} in the periodic (compact) setting. Here, we extend some results to the noncompact almost periodic setting.

%
%
%

\begin{proof}[Proof of Theorem \ref{thm:HbarInverse}] We recall that $\overline{H}_i(0) = -\inf f_i$ for $i=1,2$. 
\begin{itemize}
    \item[(i)] We let $a=\inf f_2$, then since $\min \overline{H}_2 = 0$ we have $a=0$. If $f_2\neq 0$ then the almost periodic function $f_2 - a \geq 0$, thus
    \begin{equation*}
        p_0 = \mathcal{M}(\sqrt{2(-a + f_2)}) > 0.
    \end{equation*}
    By the representation formula \eqref{eq:presentationQuad}, we have $\overline{H}_2(p) = 0$ for $p \in [-p_0,p_0]$. Therefore, the assumptions imply that $p^* > p_0$, hence there exits an exact sublinear corrector $u\in C(\R)$ to 
    \begin{equation*}
        \frac{1}{2}|p^* + u'(x)|^2 - f_2(x) = \overline{H}_2(p^*) = \frac{1}{2}|p^*|^2, \qquad x\in \R. 
    \end{equation*}
    On the positive branch of the inverse function of $p\mapsto \frac{1}{2}|p|^2$, we have
    \begin{equation*}
        p^* + u'(x) = \sqrt{|p^*|^2 + 2f_2(x)} \qquad\Longrightarrow\qquad 
            u'(x) \geq 0 \qquad\text{for}\;x\in \R.
    \end{equation*}
    We note that $u'\in \mathrm{AP}(\R)$, thus $\mathcal{M}(u') > 0$ if $u'\neq 0$. However, thanks to \eqref{eq:presentationQuad} we have
    \begin{align*}
        \mathcal{M}(u'(x)) = 
        \mathcal{M}\left(\sqrt{2(\overline{H}_2(p^*) + f_2)}\right) - p^* = 0
    \end{align*}
    This means $u'\equiv 0$, and thus $f_2\equiv 0$.
    
    \item[(ii)] If $f_1,f_2$ have the same distribution, then $\mathcal{M}(\phi\circ f_1) = \mathcal{M}(\phi\circ f_2)$ for all $\phi \in C(\R)$. Let $a_1 = \inf f_1$ and $a_2=\inf f_2$. Let us assume that $m_1<m_2$. We choose $c\in (a_1,a_2)$ and $\phi\in C(\R)$ such that
    \begin{equation*}
        \phi(s) = \max\{c-s, 0\} = \begin{cases}
            0,  & s\geq c \\
            c - s, & s<c. 
        \end{cases}
    \end{equation*}
    Then $\phi\circ f_2(x) = 0$ , and $\phi\circ f_1(x) \geq 0$ for all $x\in \R$, thus $\mathcal{M}(\phi\circ f_1) \geq 0$ with equality only if $\phi\circ f \equiv 0$ by Lemma \ref{lem:basicAPR}. However, by assumption we have $\mathcal{M}(\phi\circ f_2) = 0 = \mathcal{M}(\phi\circ f_1)$.
    Thus $\phi\circ f_1 \equiv 0$, which means $f_1(x) \geq c$ for all $x\in \R$, a contradiction to $c\in (a_1,a_2)$. We therefore must obtain $a_1=a_2 = a$, and consequently $\overline{H}_1(0) = \overline{H}_2(0) = -a$. Similarly, we also obtain $\sup f_1 = \sup f_2$.
    For $p\in [-p_0,p_0]$ we have $\overline{H}_1 = \overline{H}_2 = -a$. For $\mu\geq -a$, we have
    \begin{align*}
        p_\mu = \mathcal{M}(\sqrt{2(\mu + f_1)}) = \mathcal{M}(\sqrt{2(\mu + f_2)}) \qquad\text{and}\qquad \overline{H}_1(p_\mu) = \overline{H}_2(p_\mu).
    \end{align*}
    Thus $\overline{H}_1\equiv \overline{H}_2$. 
    \medskip

    \noindent
    Conversely, if $\overline{H}_1\equiv \overline{H}_2 \equiv \overline{H}$ then we can define
    \begin{equation*}
        a = -\overline{H}(0) = \inf f_1 = \inf f_2, 
        \qquad 
        b = \max\{\sup f_1,\sup f_2\}.
    \end{equation*}
    The cumulative distribution functions in the Lebesgue-Stiejelt sense of $\mu_{f_1}$ and $\mu_{f_2}$ are defined by, respectively, $G_{f_i}(s) = \mu_{f_i}((-\infty, s])$ for $i=1,2$. 
    We define $G  = G_{f_1} - G_{f_2}$, then $\mathrm{supp}\;G \subset [a,b]$ and $G$ is right-continuous. 
    From the representation formula of $\overline{H}$ we have
    \begin{align*}
    \mathcal{M}\big(\sqrt{2(\mu + f_1)}\big) = \mathcal{M}\big(\sqrt{2(\mu + f_2)}\big) \quad \text{for all}\;\mu \geq \overline{H}(0).
    \end{align*}
    Therefore 
    \begin{equation}\label{eq:G}
         \int_{a}^\infty (\mu + s)^{\frac{1}{2}}\;dG(s) = 0 \qquad\text{for all}\; \mu \geq -a.
    \end{equation}
    We define for $k\in \N$ the functions $G_k(x) = \int_a^x G_{k-1}(s)\;ds$, starting with $G_0 = G$. From \eqref{eq:G}, integration by parts in the Lebesgue-Stieltjes sense, and induction, we have
    \begin{equation*}
        \int_a^b G_k(s)(\mu+s)^{-\frac{k+1}{2}}\;ds = 0 \qquad \mu > -a ,\quad  k = 0,1,2,\ldots. 
    \end{equation*}
    We deduce that 
    \begin{align*}
        \int_a^b G_k(s)\left(\frac{\mu}{\mu+s}\right)^{\frac{k+1}{2}}\;ds = 0 \qquad \mu > -a ,\quad  k = 0,1,2,\ldots. 
    \end{align*}
    Let $\mu\to \infty$ we deduce that
    \begin{equation*}
        \int_a^b G_k(s)\;ds = 0 \qquad\Longrightarrow\qquad \int_a^b s^k G(s)\;ds = 0 \qquad\text{for all}\;k = 0,1,2,\ldots. 
    \end{equation*}
    by integration by parts. As $G\in L^1([a,b])$, we can approximate it by smooth functions, and then by polynomials (Weierstrass Approximation Theorem) to deduce that $G = 0$ a.e. in $[a,b]$, and thus $G=0$ everywhere since it is right-continuous, and $G(b) = 0$ from the definitions of $\mu_{f_1}$ and $\mu_{f_2}$. 

	    \item[(iii)] Similar to the previous result, we note that \eqref{eq:Mkcheck} follows by definition of distribution and by Weierstrass approximation theorem, since both $V_1,V_2$ are bounded.

    \item[(iv)] It is clear that if $a_0=b_0$ and $(a_1,\ldots, a_m) = (b_1,\ldots, b_m)$ up to a permutation then $f_1$ and $f_2$ have the same distribution, thanks to the mean value formula in the quasi-periodic case. For the other direction, let us assume that both $f_1,f_2$ have $m$ modes, in the sense that 
    \begin{equation*}
    \begin{aligned}
    f_1(x) = a_0 + \sum_{j=1}^m a_{j} \cos(2\pi \lambda_{j}x + \phi_{j})\quad\text{and}\quad 
    f_2(x) = b_0 + \sum_{j=1}^m b_{j} \cos(2\pi \mu_{j}x + \psi_{j}).     
   \end{aligned}
    \end{equation*}
   Since $f_1,f_2$ have the same distribution, $a_0=b_0$.  For $t\in \R$, we choose $    \phi(x) = e^{tx}$ for $x\in \R$.   
We obtain that, if 
\begin{equation}
g(x) = c_0 + \sum_{j=1}^n c_j\cos( 2\pi \theta_j x + \varpi_j)
\end{equation}
then
    \begin{equation*}
    \mathcal{M}(\phi\circ g) = e^{tc_0} \int_{\T^m}  \prod_{j=1}^me^{tc_{j}\cos(2\pi \theta_{j}x_j + \varpi_{j})}\;dx = 
    e^{tc_0}   \prod_{j=1}^m \int_0^1 e^{tc_{j}\cos(2\pi x)}\;dx.
    \end{equation*}
	In other words, we have
    \begin{equation}\label{eq:sameM}
	\mathcal{M}(\phi\circ f_1) =  e^{ta_0} \prod_{j=1}^m I_0(ta_j)
	= e^{tb_0} \prod_{j=1}^m I_0(tb_j) = 	\mathcal{M}(\phi\circ f_2)
    \end{equation}
    	where
    	\begin{equation*}
    	I(t) = \int_0^1 e^{t\cos(2\pi x)}\;dx.
    	\end{equation*}
    	By Jensen's inequality we have $1 = \exp\left( {t \int_0^1 \cos(2\pi x)\;dx}\right) \leq \int_0^1e^{t\cos 2\pi x}\;dx = I(t) \leq e^{|t|}$.
    Set $\gamma(t) = \log I(t)$, then $0<\gamma(t)\leq |t|$ for $t\in \R$.
    	We can verify that $\gamma(t)=\log(I_0(t))$ is an analytic function in $\R$, and thus
    	\begin{equation*}
    		\gamma(t) = \sum_{k=0}^\infty \frac{\gamma^{(k)}(0)}{k!}t^k, \qquad t\in \R. 
    	\end{equation*}
    	If there is only finitely many terms $\gamma^{(k)}(0) \neq 0$, then $\gamma(t)$ must be a polynomial as it is analytic. However, it cannot happen since as a polynomial, the condition $0<\gamma(t)\leq |t|$ cannot be true. Therefore, there must exists infinitely many $k\in \N$ such that $\gamma^{(k)}(0) \neq 0$. 
    	Since $a_0=b_0$, we deduce from \eqref{eq:sameM} that
    	$\sum_{j=1}^m \gamma(t a_j) = \sum_{j=1}^m \gamma(t b_	j)$ for $t\in \R$. 
	It is easy to compute that $\gamma^{(2k+1)}(0) = 0$. 
	Taking derivative $2	k$-times at $t=0$ we have
	\begin{equation*}
	\gamma^{(2k)}(0)	\sum_{j=1}^m a_j^{2k} = \gamma^{(2k)}(0)	\sum_{j=1}^m b_j^{2k} \qquad\Longrightarrow\qquad 
		\sum_{j=1}^m a_j^{2k_n}  = \sum_{j=1}^m b_j^{2k_n}
	\end{equation*}
	along a sequence of integer $k_n\in \N$. 	
	This means $(a_1,\ldots, a_m)$ and $(b_1,\ldots, b_m)$ are equal up to a permutation $\pi: (1,2,\ldots, n)\to (1,2,\ldots, n)$.	
\end{itemize}
\end{proof}

\subsection{Generalization}
Theorem \ref{thm:HbarInverse} can be generalized to the general case
\begin{equation}\label{eq:gene-ham}
    H(x,p) = h(p) - f(x), \qquad (x,p)\in \R\times \R,
\end{equation}
 with the following assumptions inspired by \cite{luo_inverse_2016}: 
 \begin{itemize}
    \item[\namedlabel{itm:H1}{$(\mathcal{H}_1)$}] Let $h\in C(\R)$ be nonnegative, convex, and coercive, with $h(p)=0$ if and only if $p=0$. Then the inverse functions $ \Phi_1:=\bigl(h|_{(-\infty,0]}\bigr)^{-1}$ and $\Phi_2:=\bigl(h|_{[0,\infty)}\bigr)^{-1}$
    are well-defined on $[0,\infty)$.
    \item[\namedlabel{itm:H2}{$(\mathcal{H}_2)$}] (Strongly Superlinear) There exists $a\in\mathbb{R}$ such that for all $k\in \N$ we have
    \begin{equation}\label{strongly superlinear definition}
        \lim_{x\longrightarrow +\infty} \frac{\psi^{(k)}(x)}{\psi^{(k-1)}(x)} = 0,
    \end{equation}
    where $\psi=\psi^{(0)}:=(h|_{[a,+\infty)})^{-1}$ and $\psi^{(k)}$ denotes the $k$-th derivative of $\psi$.
\end{itemize}

We note that \ref{itm:H2} includes $h(p) = e^p$ or $H(p)= (c+|p)^\gamma$ for $p$ large, $c\geq 0$ and $\gamma>1$. The following result extends the one-dimensional representation in \cite[Theorem 1.3]{luo_inverse_2016} and \cite{hu_polynomial_2025} to almost periodic potentials and characterizes the existence of exact sublinear correctors for \eqref{eq:CPdelta}. We only sketch the proof, as the main ideas are already apparent from the classical mechanics case.

\begin{thm}\label{thm:generalInverse}
Consider the Hamiltonian of the form \eqref{eq:gene-ham} where $h$ satisfies \ref{itm:H1} and $f\in \mathrm{AP}(\R)$. 
\begin{enumerate}[(i)]
    \item Let $a = \inf f$. Then
    $\overline{H}(p) \geq -a$ for all $p\in \mathbb{R}$ and $\overline{H}(0) = -a$. Furthermore, $\overline{H}$ is convex.

\item Let $\Phi_1 = \left(h|_{(-\infty,0]}\right)^{-1}$ and $\Phi_2 = \left(h|_{[0,+\infty)}\right)^{-1}$, and
\begin{equation*}
     p_0^- = \mathcal{M}(\Phi_1\circ f), \qquad 
     p_0^+ = \mathcal{M}(\Phi_2\circ f). 
\end{equation*}
    We have 
    \begin{equation}\label{eq:lemrep1Hbar}
    \begin{cases}
    \begin{aligned}
        \mathcal{M}\big(\Phi_1\circ \left(\overline{H}(p) + f\right)\big) 
            &= p  
            &&\quad\text{if}\quad p\in \left(-\infty, p_0^-\right),\\
        \overline{H}(p) &= -a
            &&\quad\text{if}\quad p\in \left[p_0^-,p_0^+\right],\\
        \mathcal{M}\big(\Phi_2\circ \left(\overline{H}(p) + f\right)\big) 
            &= p  
            &&\quad\text{if}\quad p\in \left(p_0^+,+\infty\right),
    \end{aligned}
    \end{cases}
    \end{equation}
 As a consequence, $\left\lbrace \overline{H} = -a\right\rbrace  = \left[p_0^-,p_0^+\right]$. For $p\notin \left[p_0^-,p_0^+\right]$, then $\overline{H}(p) > 0$ and there exists a unique (up to adding a constant) exact $C^1(\mathbb{R})$ sublinear corrector to the cell problem \eqref{eq:CPdelta}.

 \item If $f_1,f_2 \in \mathrm{AP}(\R)$ have the same distribution in the sense of \eqref{eq:same-dis}, then the corresponding effective Hamiltonians satisfies $\overline{H}_1\equiv \overline{H}_2$. Conversely, if $h$ satisfies \ref{itm:H2}, then $\overline{H}_1\equiv \overline{H}_2$ implies that $f_1,f_2$ have the same distribution in the sense of \eqref{eq:same-dis}.

 \item Suppose $\overline H(c_0)=h(c_0)$ for some $c_0>0$ with $h'(c_0)\neq0$, and $\min_\R\overline H=\min_\R h$. Then $V\equiv0$. As a consequence, if $\overline H(c)=h(c)$ for every $c\in\R$, then $V\equiv0$.
\end{enumerate}
\end{thm}

\begin{proof} We omit the proofs of (ii) and (iv) as they are similar to the mechanics Hamiltonian. For (i), let $\delta>0$ and let $w_\delta\in \mathrm{Lip}(\mathbb{R})\cap \mathrm{BUC}(\mathbb{R})$ be the viscosity solution to
\begin{equation}\label{eq:CPdelta}
    \overline{H}(p) - \delta \leq h(p+Dw_\delta(x)) - f(x) \leq \overline{H}(p) + \delta, \qquad x\in \R.
\end{equation}
Since $w$ is differentiable almost everywhere in $\mathbb{R}^n$ and $h\geq 0$, we have 
\begin{equation*}
    - f(x)\leq \overline{H}(p) + \delta \quad \text{for a.e.}\;x\in \R \qquad\Longrightarrow\qquad 
    -\inf f = \sup (-f) \leq \overline{H}(p) +\delta . 
\end{equation*}
Let $\delta\to 0$ we obtain $\overline{H}\geq -\inf_\R f$.
When $p=0$ the cell problem \eqref{eq:CPdelta} becomes
\begin{equation}\label{eq:lema1}
    \overline{H}(0) - \delta \leq h(Dw_\delta(x)) -f(x) \leq \overline{H}(0) + \delta.
\end{equation}
Let $z_k\in \R$ be such that $w_\delta(z_k) < \inf_\R w_\delta + \frac{1}{k}$ and $u_{k}(x) = w_\delta(x) + \frac{1}{k}|x-z_k|^2$ for $x\in \R$.
We observe that $u_{k}$ is bounded below and $u_{k}(x)\rightarrow +\infty$ as $|x|\rightarrow \infty$. Thus $u_{k}$ has a global minimum at some $y_k\in \mathbb{R}$, and
\begin{equation*}
    w_\delta(y_k) + \frac{1}{k}|y_k-z_k|^2= u_k(y_k) \leq u_k(z_k) = w_\delta(z_k) < \inf w_\delta + \frac{1}{k} \leq w_\delta(y_k) + \frac{1}{k}.
\end{equation*}
Thus $|y_k-z_k|^2 \leq 1$ for all $k\in \mathbb{N}$. We also have that $D^-u_k(y_k) = D^-w_\delta(y_k) + \frac{2}{k}(y_k-z_k)$ for $k\in \mathbb{N}.$
Since $0\in D^-u_k(y_k)$, there exists $p_k \in D^-w_\delta(y_k)$ such that $p_k+ \frac{2}{k}(y_k-z_k)  = 0$ for all $k\in \mathbb{N}.$. 
Let $k\rightarrow \infty$ we have $|p_k|\rightarrow 0$, as $|y_k-z_k|\leq 1$. The supersolution test for \eqref{eq:lema1} at $y_k$ gives us 
\begin{equation*}
\overline{H}(0) - \delta \leq h(p_k) - f(y_k) \leq h(p_k) - \inf f \qquad\text{for all}\; k\in \mathbb{N}.
\end{equation*}
Let $k\rightarrow \infty$ we have $\overline{H}(0) - \delta \leq -\inf_\R f$, thus $\overline{H}(0) = -\inf_\R f$ since $\delta>0$ is chosen arbitrary.

For (iii), the implication that $\mu_{f_1}=\mu_{f_2}$ implying $\overline{H}_1 \equiv \overline{H}_2$ is similar to Theorem \ref{thm:HbarInverse}. Conversely, if $\overline{H}_1 \equiv \overline{H}_2$ and $h$ satisfies \ref{itm:H2}, then similar to the proof of Theorem \ref{thm:HbarInverse}, we obtain 
\begin{equation*}
    \int_{-a}^\infty \psi'(\mu+s) G(s)\;ds = 0 \qquad\text{for all}\;\mu\geq -a.
\end{equation*}
Let $b>\max\{\sup f_1,\sup f_2\}$.
For $\mu = m \geq -a$, let $I_m = [m,b+m]$ and let $x_m\in I_m$ such that $|\psi'(x_m)| = \max_{x\in I_m}|\psi'(x)|$ then
\begin{equation*}
    \sup_{\alpha\in [0,b]}\frac{|\psi'(x_m) - \psi'(m+s)|}{|\psi'(x_m)|} \leq \sup_{x\in I_m}\frac{T |\psi''(x)|}{|\psi'(x)|} \longrightarrow 0
\end{equation*}
as $m\to\infty$ by \ref{itm:H2}. This implies that
\begin{equation*}
\int_0^T G(\alpha)\;d\alpha = \lim_{m\longrightarrow \infty} \int_0^T \frac{\psi'(x_m) - \psi'(m+s)}{\psi'(x_m)} G(s)\;ds = 0.
\end{equation*}
Define $G_0:=G$ and $G_k(\alpha):=\int_0^\alpha G_{k-1}(s)\,ds$ for $k\ge1$. Repeated integration by parts, followed by the same estimate, gives $G_k(0)=G_k(T)=0$ and $\int_a^b s^k G(s)\;ds = 0$ and the conclusion follows. 
\end{proof}

\vspace{40pt}

\bibliography{refs}

@misc{liu_quantitative_2026,
	title = {Quantitative homogenization for static contact {Hamilton}-{Jacobi} equations},
	url = {http://arxiv.org/abs/2604.02693},
	doi = {10.48550/arXiv.2604.02693},
	urldate = {2026-12-15},
	publisher = {arXiv},
	author = {Liu, Gengyu and Tu, Son N. T. and Zhang, Jianlu},
	month = apr,
	year = {2026},
	note = {arXiv:2604.02693 [math.AP]},
}

@article{ishii_asymptotic_2008,
	title = {Asymptotic solutions for large time of {Hamilton}-{Jacobi} equations in euclidean \$n\$ space},
	volume = {25},
	issn = {1873-1430},
	url = {http://www.numdam.org/articles/10.1016/j.anihpc.2006.09.002/},
	doi = {10.1016/j.anihpc.2006.09.002},
	language = {en},
	number = {2},
	urldate = {2024-11-13},
	journal = {Annales de l'I.H.P. Analyse non linéaire},
	author = {Ishii, Hitoshi},
	year = {2008},
	pages = {231--266},
}

@article{crandall_users_1992,
	title = {User's guide to viscosity solutions of second order partial differential equations},
	url = {http://arxiv.org/abs/math/9207212v1; http://arxiv.org/pdf/math/9207212v1},
	journal = {Bull. Amer. Math. Soc. (N.S.) 27 (1992) 1-67},
	author = {Crandall, Michael G. and Ishii, Hitoshi and Lions, Pierre-Louis},
	month = jul,
	year = {1992},
}

@article{bourgain_distribution_1998,
	title = {On the {Distribution} of {Free} {Path} {Lengths}¶for the {Periodic} {Lorentz} {Gas}},
	volume = {190},
	issn = {1432-0916},
	url = {https://doi.org/10.1007/s002200050249},
	doi = {10.1007/s002200050249},
	language = {en},
	number = {3},
	urldate = {2026-12-08},
	journal = {Communications in Mathematical Physics},
	author = {Bourgain, Jean and Golse, François and Wennberg, Bernt},
	month = jan,
	year = {1998},
	pages = {491--508},
}

@article{bounemoura_ergodization_2016,
	title = {Ergodization time for linear flows on tori via geometry of numbers},
	volume = {106},
	issn = {1420-8938},
	url = {https://doi.org/10.1007/s00013-015-0848-0},
	doi = {10.1007/s00013-015-0848-0},
	language = {en},
	number = {2},
	urldate = {2026-12-08},
	journal = {Archiv der Mathematik},
	author = {Bounemoura, Abed},
	month = feb,
	year = {2016},
	pages = {129--133},
}

@misc{tu_convergence_2026,
	title = {Convergence {Rate} of {Birkhoff} {Average} for {Toral} {Quasi}-{Periodic} {Rotations} and {Applications}},
	url = {http://arxiv.org/abs/2608.02489},
	doi = {10.48550/arXiv.2608.02489},
	urldate = {2026-10-02},
	publisher = {arXiv},
	author = {Tu, Son N. T. and Zhang, Jianlu and Zhu, Siyao},
	month = sep,
	year = {2026},
	note = {arXiv:2608.02489 [math.AP]},
}

@misc{sorrentino_homogenization_2019,
	title = {On the {Homogenization} of the {Hamilton}-{Jacobi} {Equation}},
	url = {http://arxiv.org/abs/1904.01359},
	doi = {10.48550/arXiv.1904.01359},
	urldate = {2026-12-03},
	publisher = {arXiv},
	author = {Sorrentino, Alfonso},
	month = apr,
	year = {2019},
	note = {arXiv:1904.01359 [math.AP]},
}

@article{gomes_mather_2012,
	title = {Mather problem and viscosity solutions in the stationary setting},
	volume = {6},
	issn = {2316-9028},
	url = {https://revistas.usp.br/spjournal/article/view/74478},
	doi = {10.11606/issn.2316-9028.v6i2p301-334},
	language = {pt-BR},
	number = {2},
	urldate = {2026-12-03},
	journal = {São Paulo Journal of Mathematical Sciences},
	author = {Gomes, Diogo A. and Oliveira, Elismar R.},
	month = dec,
	year = {2012},
	pages = {301--334},
}

@book{kuipers_uniform_1974,
	title = {Uniform {Distribution} of {Sequences}},
	isbn = {978-0-486-14999-8},
	language = {en},
	publisher = {Courier Corporation},
	author = {Kuipers, L. and Niederreiter, H.},
	month = may,
	year = {1974},
	note = {},
}

@article{fathi_weak_2007,
	title = {Weak kam theorem on non compact manifolds},
	volume = {14},
	issn = {1420-9004},
	url = {https://doi.org/10.1007/s00030-007-2047-6},
	doi = {10.1007/s00030-007-2047-6},
	language = {en},
	number = {1},
	urldate = {2024-09-08},
	journal = {Nonlinear Differential Equations and Applications NoDEA},
	author = {Fathi, Albert and Maderna, Ezequiel},
	month = oct,
	year = {2007},
	pages = {1--27},
}

@article{ishii_perrons_1987,
	title = {Perron's method for {Hamilton}–{Jacobi} equations},
	volume = {55},
	url = {https://doi.org/10.1215/S0012-7094-87-05521-9},
	doi = {10.1215/S0012-7094-87-05521-9},
	number = {2},
	journal = {Duke Mathematical Journal},
	author = {Ishii, Hitoshi},
	year = {1987},
	pages = {369--384},
}

@article{fathi_theoreme_1997,
	title = {Théorème {KAM} faible et théorie de {Mather} sur les systèmes lagrangiens},
	volume = {324},
	issn = {0764-4442},
	url = {https://www.sciencedirect.com/science/article/pii/S0764444297878834},
	doi = {10.1016/S0764-4442(97)87883-4},
	number = {9},
	urldate = {2026-11-26},
	journal = {Comptes Rendus de l'Académie des Sciences - Series I - Mathematics},
	author = {Fathi, Albert},
	month = may,
	year = {1997},
	pages = {1043--1046},
}

@article{lions_correctors_2003,
	title = {Correctors for the homogenization of {Hamilton}-{Jacobi} equations in the stationary ergodic setting},
	volume = {56},
	copyright = {Copyright © 2003 Wiley Periodicals, Inc.},
	issn = {1097-0312},
	url = {https://onlinelibrary.wiley.com/doi/abs/10.1002/cpa.10101},
	doi = {10.1002/cpa.10101},
	language = {en},
	number = {10},
	urldate = {2024-11-06},
	journal = {Communications on Pure and Applied Mathematics},
	author = {Lions, Pierre-Louis and Souganidis, Panagiotis E.},
	year = {2003},
	note = {\_eprint: https://onlinelibrary.wiley.com/doi/pdf/10.1002/cpa.10101},
	pages = {1501--1524},
}

@article{han_remarks_2022,
	title = {Remarks on the {Vanishing} {Viscosity} {Process} of {State}-{Constraint} {Hamilton}–{Jacobi} {Equations}},
	volume = {86},
	copyright = {2022 The Author(s), under exclusive licence to Springer Science+Business Media, LLC, part of Springer Nature},
	issn = {1432-0606},
	url = {https://link.springer.com/article/10.1007/s00245-022-09874-z},
	doi = {10.1007/s00245-022-09874-z},
	language = {en},
	number = {1},
	urldate = {2025-07-30},
	journal = {Applied Mathematics \& Optimization},
	publisher = {Springer US},
	author = {Han, Yuxi and Tu, Son N. T.},
	month = aug,
	year = {2022},
	note = {Company: Springer
Distributor: Springer
Institution: Springer
Label: Springer
Number: 1},
	pages = {1--42},
}

@article{tran_rigidity_2018,
	title = {A rigidity result for effective {Hamiltonians} with 3-mode periodic potentials},
	volume = {334},
	issn = {0001-8708},
	url = {http://www.sciencedirect.com/science/article/pii/S0001870818302482},
	doi = {https://doi.org/10.1016/j.aim.2018.06.017},
	journal = {Advances in Mathematics},
	author = {Tran, Hung V. and Yu, Yifeng},
	year = {2018},
	pages = {300 -- 321},
}

@article{mather_action_1991,
	title = {Action minimizing invariant measures for positive definite {Lagrangian} systems},
	volume = {207},
	issn = {1432-1823},
	url = {https://doi.org/10.1007/BF02571383},
	doi = {10.1007/BF02571383},
	language = {en},
	number = {1},
	urldate = {2023-12-17},
	journal = {Mathematische Zeitschrift},
	author = {Mather, John N.},
	month = may,
	year = {1991},
	pages = {169--207},
}

@article{luo_inverse_2016,
	title = {Some {Inverse} {Problems} in {Periodic} {Homogenization} of {Hamilton}-{Jacobi} {Equations}},
	volume = {221},
	issn = {1432-0673},
	url = {https://doi.org/10.1007/s00205-016-0993-z},
	doi = {10.1007/s00205-016-0993-z},
	language = {en},
	number = {3},
	urldate = {2019-12-04},
	journal = {Archive for Rational Mechanics and Analysis},
	author = {Luo, Songting and Tran, Hung V. and Yu, Yifeng},
	month = sep,
	year = {2016},
	pages = {1585--1617},
}

@incollection {JurgenKAM1999,
    AUTHOR = {P\"{o}schel, J\"{u}rgen},
     TITLE = {A lecture on the classical {KAM} theorem},
 BOOKTITLE = {Smooth ergodic theory and its applications ({S}eattle, {WA},
              1999)},
    SERIES = {Proc. Sympos. Pure Math.},
    VOLUME = {69},
     PAGES = {707--732},
 PUBLISHER = {Amer. Math. Soc., Providence, RI},
      YEAR = {2001},
      ISBN = {0-8218-2682-4},
   MRCLASS = {37J40 (37K55 70H08)},
  MRNUMBER = {1858551},
MRREVIEWER = {Enrico\ Valdinoci},
       DOI = {10.1090/pspum/069/1858551},
       URL = {https://doi.org/10.1090/pspum/069/1858551},
}

@article{hu_polynomial_2025,
	title = {Polynomial convergence rate for quasi-periodic homogenization of {Hamilton}-{Jacobi} equations and application to ergodic estimates},
	volume = {50},
	copyright = {All rights reserved},
	issn = {0360-5302},
	url = {https://doi.org/10.1080/03605302.2024.2446459},
	doi = {10.1080/03605302.2024.2446459},
	number = {1-2},
	urldate = {2025-01-31},
	journal = {Communications in Partial Differential Equations},
	publisher = {Taylor \& Francis},
	author = {Hu, Bingyang and Tu, Son N.T. and Zhang, Jianlu},
	month = feb,
	year = {2025},
	note = {\_eprint: https://doi.org/10.1080/03605302.2024.2446459},
	pages = {211--244},
}

@book{bohr_almost_periodic_1947,
  author = {Bohr, Harald},
  title = {Almost {P}eriodic {F}unctions},
  publisher = {Chelsea Publishing Co., New York},
  year = {1947},
  pages = {ii+114},
  mrclass = {42.4X},
  mrnumber = {20163},
}

@book{katznelson_introduction_2004,
  address = {Cambridge},
  edition = {3},
  series = {Cambridge {Mathematical} {Library}},
  title = {An {Introduction} to {Harmonic} {Analysis}},
  isbn = {978-0-521-83829-0},
  url = {https://www.cambridge.org/core/books/an-introduction-to-harmonic-analysis/67C4CE356E7420BA17F3F1337291EF82},
  doi = {10.1017/CBO9781139165372},
  urldate = {2024-01-22},
  publisher = {Cambridge University Press},
  author = {Katznelson, Yitzhak},
  year = {2004},
}

@book{evans_measure_2015,
  address = {New York},
  title = {Measure {Theory} and {Fine} {Properties} of {Functions}, {Revised} {Edition}},
  isbn = {978-0-429-16148-3},
  doi = {10.1201/b18333},
  publisher = {Chapman and Hall/CRC},
  author = {Evans, Lawrence Craig and Gariepy, Ronald F.},
  month = apr,
  year = {2015},
}

@book{tran_hamilton-jacobi_2021,
  title = {{Hamilton}--{Jacobi} {Equations}: {Theory} and {Applications}},
  isbn = {978-1-4704-6555-1},
  shorttitle = {Hamilton-{Jacobi} {Equations}},
  language = {en},
  publisher = {American Mathematical Society},
  author = {Tran, Hung V.},
  year = {2021},
  volume = {213},
  series = {Graduate studies in Mathematics},
}

@incollection{Ishii_almost_periodic_1999,
  author = {Ishii, Hitoshi},
  title = {Almost periodic homogenization of {H}amilton-{J}acobi equations},
  booktitle = {International {C}onference on {D}ifferential {E}quations, {V}ol. 1, 2 ({B}erlin, 1999)},
  pages = {600--605},
  publisher = {World Sci. Publ., River Edge, NJ},
  year = {2000},
  isbn = {981-02-4359-6},
  mrclass = {35B27 (35B15 35F20)},
  mrnumber = {1870203},
}

@book{cannarsa_semiconcave_2004,
  address = {Boston, MA},
  title = {Semiconcave {Functions}, {Hamilton}—{Jacobi} {Equations}, and {Optimal} {Control}},
  copyright = {http://www.springer.com/tdm},
  isbn = {978-0-8176-4336-2 978-0-8176-4413-0},
  url = {http://link.springer.com/10.1007/b138356},
  doi = {10.1007/b138356},
  language = {en},
  urldate = {2025-01-21},
  publisher = {Birkhäuser},
  author = {Cannarsa, Piermarco and Sinestrari, Carlo},
  year = {2004},
}

@book{Lions1982GeneralizedEquations,
  title = {{Generalized Solutions of Hamilton–Jacobi Equations}},
  year = {1982},
  author = {Lions, Pierre-Louis},
  series = {Chapman {\&} Hall/CRC research notes in mathematics series},
  publisher = {Pitman},
  url = {https://books.google.com/books?id=qxGoAAAAIAAJ},
  isbn = {9780273085560},
}

@book{bardi_optimal_1997,
  series = {Modern {Birkhäuser} {Classics}},
  title = {Optimal {Control} and {Viscosity} {Solutions} of {Hamilton}–{Jacobi}–{Bellman} {Equations}},
  isbn = {978-0-8176-4755-1},
  doi = {10.1007/978-0-8176-4755-1},
  publisher = {Birkhäuser Basel},
  author = {Bardi, Martino and Capuzzo-Dolcetta, I.},
  year = {1997},
}

@article{davini_convergence_2016,
  title = {Convergence of the solutions of the discounted {Hamilton}–{Jacobi} equation: {Convergence} of the discounted solutions},
  volume = {206},
  issn = {0020-9910, 1432-1297},
  shorttitle = {Convergence of the solutions of the discounted {Hamilton}–{Jacobi} equation},
  url = {http://link.springer.com/10.1007/s00222-016-0648-6},
  doi = {10.1007/s00222-016-0648-6},
  language = {en},
  number = {1},
  urldate = {2020-03-30},
  journal = {Inventiones mathematicae},
  author = {Davini, Andrea and Fathi, Albert and Iturriaga, Renato and Zavidovique, Maxime},
  month = oct,
  year = {2016},
  pages = {29--55},
}

@article{fathi_pde_2005,
  title = {{PDE} aspects of {Aubry}-{Mather} theory for quasiconvex {Hamiltonians}},
  volume = {22},
  issn = {1432-0835},
  url = {https://doi.org/10.1007/s00526-004-0271-z},
  doi = {10.1007/s00526-004-0271-z},
  language = {en},
  number = {2},
  urldate = {2020-06-24},
  journal = {Calculus of Variations and Partial Differential Equations},
  author = {Fathi, Albert and Siconolfi, Antonio},
  month = feb,
  year = {2005},
  pages = {185--228},
}

@article{fathi_existence_2004,
  title = {Existence of {C1} critical subsolutions of the {Hamilton}-{Jacobi} equation},
  volume = {155},
  issn = {1432-1297},
  url = {https://doi.org/10.1007/s00222-003-0323-6},
  doi = {10.1007/s00222-003-0323-6},
  language = {en},
  number = {2},
  urldate = {2024-11-12},
  journal = {Inventiones mathematicae},
  author = {Fathi, Albert and Siconolfi, Antonio},
  month = feb,
  year = {2004},
  pages = {363--388},
}

@article{Lions1986HomogenizationEquations,
  title = {{Homogenization of Hamilton-Jacobi equations}},
  year = {1986},
  journal = {Unpublished preprint},
  author = {Lions, Pierre-Louis and Papanicolaou, George and Varadhan, Srinivasa R S},
}

@article{naito_fractal_1996,
  title = {Fractal dimensions of almost periodic attractors},
  volume = {16},
  issn = {0143-3857, 1469-4417},
  url = {https://www.cambridge.org/core/product/identifier/S014338570000910X/type/journal_article},
  doi = {10.1017/S014338570000910X},
  language = {en},
  number = {4},
  urldate = {2024-01-23},
  journal = {Ergodic Theory and Dynamical Systems},
  author = {Naito, Koichiro},
  month = aug,
  year = {1996},
  pages = {791--803},
}

@article{rynne_fractal_1998,
  title = {The fractal dimension of quasi-periodic orbits},
  volume = {18},
  issn = {1469-4417, 0143-3857},
  url = {https://www-cambridge-org.proxy2.cl.msu.edu/core/journals/ergodic-theory-and-dynamical-systems/article/fractal-dimension-of-quasiperiodic-orbits/161E56762773749EC2FC4D71E1597E40},
  doi = {10.1017/S0143385798120886},
  language = {en},
  number = {6},
  urldate = {2024-06-11},
  journal = {Ergodic Theory and Dynamical Systems},
  author = {Rynne, Bryan P.},
  month = dec,
  year = {1998},
  pages = {1467--1471},
}
\bibliographystyle{acm}

\end{document}